\documentclass[letter,9pt]{article}
\usepackage[scale=.83]{geometry}
\usepackage[affil-it]{authblk}
\usepackage{amssymb,amsmath,amsthm,amsbsy}

\usepackage{physics}
\usepackage{graphicx}
\usepackage{epstopdf}
\usepackage{epsfig}
\usepackage{multicol}
\usepackage{graphicx}
\usepackage{caption}
\usepackage{subcaption}
\usepackage{multirow}
\usepackage{algorithm,algorithmic}
\usepackage{setspace}
\usepackage{color}
\usepackage{tablefootnote}
\usepackage{nomencl}
\makenomenclature
\usepackage{lineno}
\usepackage{svg}
\usepackage{pdfpages}
\usepackage{comment}
\usepackage{booktabs}
\usepackage{nomencl}
\makenomenclature
\usepackage{ifthen}

\usepackage{microtype} % Slightly tweak font spacing for aesthetics

\usepackage{titlesec} % Allows customization of titles
\usepackage[toc,title]{appendix}
\usepackage{hyperref}
\usepackage{cleveref}

\titleformat{\section}[block]{\large\scshape\centering}{\thesection.}{1em}{} % Change the look of the section titles
\titleformat{\subsection}[block]{\large}{\thesubsection.}{1em}{} % Change the look of the section titles

\title{\textbf{Modeling Higher Nonlinear Modes From Data Using Spectral Submanifolds} \\[1em] \Large (submitted to Nonlinear Dynamics)}

\author{Ahmed Amr Morsy$^{1}$}
\author{Larissa Richter$^{2}$}
\author{Kerstin Avila$^{2}$}
\author{George Haller$^{1}$}

\affil{$^{1}$ 
	Institute for Mechanical Systems, ETH Zürich, 8092 Zurich, Switzerland}
\affil{$^{2}$ Institute of Physics, Carl von Ossietzky University of Oldenburg,
26129 Oldenburg,
Germany}
\date{}

\renewcommand{\vec}[1]{\boldsymbol{\mathrm{#1}}}     
\newcommand{\mat}[1]{\boldsymbol{#1}}           % for matrices

\newcommand{\vt}[3]{\vec{#1}_\text{#2}^\text{#3}}
\begin{document}
\graphicspath{{figures/}}
\maketitle 
\section{abstract} 
Spectral Submanifolds (SSMs) are invariant manifolds tangent to spectral subspaces at attracting fixed points of autonomous nonlinear mechanical systems. The dominant dynamics near such a fixed point are captured by the slowest SSM, whose internal dynamics act as a reduced-order model with which decaying trajectories synchronize exponentially fast. These internal dynamics can be inferred from decaying trajectories and used to predict the forced response near a 1:1 resonance between periodic forcing and the lowest natural frequency of the system. The same approach, however, does not extend to higher modes of the system. Here we close this gap by introducing a data-driven SSM identification method that enables two advances: identification of nonlinear modal characteristics of higher modes and prediction of their resonant periodic and quasi-periodic responses. We demonstrate our method by applying it to examples including nonlinear beam vibrations and experimental nonlinear tank sloshing.
        
        \noindent\textbf{Keywords}: nonlinear dynamics, spectral submanifolds, model reduction, data-driven modeling, nonlinear normal modes, higher modes, sloshing	

\section{Introduction}
\label{section:introduction}
Reliable low-dimensional modeling of nonlinear dynamics is increasingly sought after across many scientific disciplines. In data-driven contexts, the aim is to rigorously construct a low-dimensional predictive model from only a small training data set. Ideally, such a model should be minimal and interpretable, derived under clearly stated assumptions, and endowed with meaningful predictive power. One such enabling theory is Spectral Submanifolds (SSMs)\cite{Haller2016,Haller2025}, which has successfully achieved this objective in applications of structural vibrations \cite{Cenedese2022a,Axas2022,Cenedese2022,Cenedese2024,Bettini2023,Morsy2025}, control of soft robots \cite{Kaundinya2026SoftRobotAdiabatic,bettini2026nonlinearspectralmodelingcontrol}, delay differential-equations \cite{Abbasciano2026DelayedSSM,Abbasciano2026GlobalBifurcations}, neuroscience \cite{Marraffa2026}, fluid-structure interactions \cite{Xu2024InvertedFlag,King2026ParametricSSM} and fluid flows \cite{Kaszas2022,Kaszas2025JointReduced}. 

Under general conditions, SSMs are low-dimensional attracting invariant manifolds emanating from non-resonant hyperbolic fixed points along their spectral subspaces \cite{La,Haller2016}. These SSMs smoothly persist when a time-dependent external forcing is added to the system. The forcing can be periodic, quasi-periodic \cite{Haro2006}, aperiodic \cite{Haller2024}, or even random \cite{xu2025nonlinear}. Buza and Haller \cite{buza2026spectral} recently proved that SSMs also exist in partial differential equations that describe nonlinear continuum vibrations. Further SSM existence results that are outside the scope of this work include those in  \cite{Haller2023,buza2024spectral,buza2025existencespectralsubmanifoldstime}. SSMLearn \cite{SSMLearn} is an open source package that learns SSMs from data. A comprehensive overview of the conceptual differences between model reduction using SSMs and other reduction techniques can be found in \cite{haller2025introduction}.

 In this work, we focus on data-driven SSM modeling whose purpose is twofold. First, we aim to identify higher nonlinear modes of a system. Second, we aim to predict the nonlinear response of the system when its higher nonlinear modes are subjected to resonant forcing. As in previous data-driven SSM studies, the training data will consist of freely-decaying trajectories of the unforced system. Although two-dimensional (2D) SSMs exist for each spectral subspace $E_{i}$ of the linearized system, SSMLearn currently learns the slowest 2D SSM $\mathcal{W}(E_{1})$, i.e. the smoothest invariant manifold tangent to the slowest eigenspace $E_{1}$ at the fixed point. This is because $\mathcal{W}(E_{1})$ is the dominant slow manifold of the system: generic trajectories are attracted the most strongly to $\mathcal{W}(E_{1})$ and hence with its internal dynamics exponentially fast. The SSM $\mathcal{W}(E_{1})$ can also be used to predict the periodic forced response of a structure based purely on unforced data \cite{Cenedese2022a,Axas2022,Bettini2025}. However, since $\mathcal{W}(E_{1})$ only captures the reduced nonlinear dynamics associated with the slowest mode, its predictive ability is limited to periodic forcing that is nearly in resonance with the natural frequency associated with the slow spectral subspace $E_{1}$.

Yet, there are many applications where the nonlinear dynamics of the remaining higher modes are of interest. Structural designs, for instance, typically require modal identification, validation and updating \cite{Ewins2000ch6} over a wide frequency range that includes many modes. Examples include metamaterial design   \cite{Lacarbonara2023}, aerospace assemblies \cite{Ewins1973,Pappa1998}, and structures interacting with fluids \cite{Wu2012,Tognarelli2004}. Furthermore, mechanical systems are often designed in a way that external forces acting on them deliberately target higher modes. Examples include MEMS overtone resonators \cite{Lu2018overtoneresonators} and atomic force microscopy applications \cite{Rodriguez2004,Garcia2012}.  

Here we show how to model the remaining, higher-order SSMs, $\mathcal{W}(E_{i})$ for $i>1$, which describe the nonlinear dynamics of higher modes from training data that still consists of only a few trajectories of the unforced system. Our method consists of two steps. First, we  learn a high-dimensional SSM, $\mathcal{W}\big(\bigoplus\limits_{k} E_k\big)$, that accurately models the training data. Second, we employ an equation-driven computation within $\mathcal{W}\big(\bigoplus\limits_{k} E_k\big)$ to find a 2D SSM, $\mathcal{W}(E_{i})$, of interest.

This paper is organized as follows. In Section \ref{section:Setup}, we introduce the setup and review the relevant SSM existence results. We present our data-driven methodology for extracting higher-order SSMs and their reduced dynamics in Section \ref{section:method}. First, we describe the generation of training data in Section \ref{subsection:trainingdata}. Next, we introduce domain-constrained regression in Section \ref{subsection:regression}. In Section \ref{section:ssmextraction}, we compute nonslow SSMs. In Section \ref{subsection:SSMbasedForcedPredictions}, we present predicting forced responses using the identified SSMs. In Section \ref{section:Examples} we present three examples that demonstrate our approach: a nonlinear oscillator chain, a finite-element model of a geometrically nonlinear beam, and experimental tank sloshing. Finally, we present our conclusions and summarize our results in Section \ref{section:conclusions}.

%One recent study \cite{conti2023reduced} uses ... snapshots .. and .. training points... No comparison is performed against SSMLearn which predicts the resonant force using ... free decay trajectories.

\section{Setup}    
\label{section:Setup}
\subsection{Spectral Submanifolds}
We consider externally forced nonlinear dynamical systems of the form
\begin{equation}
    \dot{\vec{x}} = \boldsymbol{\boldsymbol{\mat{A}}} \vec{x} + \vec{f}_{0}(\vec{x})+ \epsilon \sum_{j=1}^{k} \vec{f}_{j} \cos\left(\Omega_{j} t + \psi_{j}\right) , \quad \vec{x}\in \mathbb{R}^{n},\quad \vec{f}_{0}:\mathbb{R}^{n} \rightarrow \mathbb{R}^{n} \quad \vec{f}_{0} = \mathcal{O}(|\vec{x}|^{2}),\quad 0 \leq \epsilon \ll 1  
    \label{eq:dynamical_system},
\end{equation}
 where $ \vec{f}_{0}\in\mathcal{C}^{r}$, and $r\in\{\mathbb{N}^{+},\infty,a\}$ with $\mathcal{C}^{a}$ denoting the class of analytic functions. The excitation frequencies can be collected in the vector $\vec{\Omega}= \left[\Omega_{1},\Omega_{2},\ldots,\Omega_{k}\right]\in\mathbb{R}_{+}^{k}$ which allows for quasi-periodic forcing as $\vec{\Omega}$ may feature rationally incommensurate frequencies with phases $\vec{\phi} = \vec{\Omega}t\in\mathbb{T}^{k}$. Corresponding to the excitation frequency $\Omega_{j}$, we have the forcing vector $\vec{f}_{j}\in \mathbb{R}^{n}$ and the phase shift $\psi_{j} \in [0,2\pi)$. 
 
 For $\epsilon=0$, the system has a fixed point at $\vec{x}=\vec{0}$, which we assume to be hyperbolic and stable. For simplicity, we also assume that $\mat{A}$ is diagonalizable. 
 We write the eigenvalue problem associated with $\mat{A}$ in the form $\mat{\mat{A}}\vec{v}_{j} = \lambda_{j}\vec{v}_{j}$ and order the eigenvalues as
 \begin{equation}
     \text{Re}\lambda_{n}\leq \text{Re}\lambda_{n-1} \leq \dots \leq \text{Re}\lambda_{2} \leq \text{Re}\lambda_{1}< 0.
     \label{eq:eigsordering}
 \end{equation}
We consider oscillatory systems with complex conjugate eigenvalues, i.e., $\text{Im}\lambda_{j}\neq0,\  j=1,\ldots,n$.  System \eqref{eq:dynamical_system} then has $n/2$ modes. We arrange the modes in ascending order according to the magnitude of the real part of the eigenvalues. Hence, mode 1 is associated with the eigenvalues $\lambda_{1,2}$ and is therefore the slowest mode. Corresponding to each mode $j$, there is a two-dimensional real eigenspace $E_{j}= \{\text{Re}\vec{v}_{2j}\ \text{Im}\vec{v}_{2j}\}$. A $d$-dimensional spectral subspace $E_{\vec{l}}$ is a direct sum of eigenspaces,
\begin{equation}
    E_{\vec{l}} = E_{l_{1}} \oplus E_{l_{2}} \oplus \ldots E_{l_{d/2}},\quad l_{i}\in\{1,2,\ldots,n/2 \}, \quad l_{i}<l_{i+1},
    \label{eq:spectralsubspace}
\end{equation}
%\vec{m}\in\mathbb{N}^{s}_{+},
where $d= \text{dim}\left(E_{\vec{l}}\right)$, and $l_{i}<l_{i+1}$ sets the ordering of the components of $\vec{l}$. If a spectral subspace is a direct sum of the first $d$ eigenspaces, then it is a slow spectral subspace because its external decay rates are stronger than its internal decay rates. The slowest spectral subspace is the eigenspace $E_{1}$. 

We denote by $\mathcal{W}(E_{\vec{l}})$ the unique, $d$-dimensional, class $\mathcal{C}^{r}$ SSM that is tangent to $E_{\vec{l}}$  at $\vec{x}=\vec{0}$ for the autonomous limit $\epsilon = 0$ of system \eqref{eq:dynamical_system}. This SSM $\mathcal{W}(E_{\vec{l}})$ exists under the sufficient conditions \cite{Haller2016,La}

\begin{equation}  \begin{gathered}\sum_{j=1}^{m}d_{j}\ \text{Re}\lambda_{j} \neq \text{Re}\lambda_{k},\\
\quad \lambda_{j} \in \text{Spect}(A|_{E_{\vec{m}}}),\quad \lambda_{k} \notin \text{Spect}(A|_{E_{\vec{m}}}), \quad d_{j}\geq0,\quad 2 \leq \sum_{j=1}^{m} d_{j} \leq \Sigma(E_{\vec{m}}),
    \label{eq:nonresonance}
\end{gathered}
\end{equation}
where 
\begin{equation}
    \Sigma(E_{\vec{m}}) = \text{Int}\left[\frac{\text{min}_{\lambda\in\text{Spect}\left(\mat{A} \right)}\text{Re}\lambda}{\text{max}_{\lambda\in\text{Spect}\left(\mat{A}|_{E} \right)}\text{Re}\lambda}\right] < r.
\end{equation} 
Exact resonances that violate condition \eqref{eq:nonresonance} occur with probability zero in real-world applications. 

For $\epsilon=0$, the internal dynamics of slow SSMs are the ideal reduced models for the full system dynamics. This is because slow SSMs are normally attracting; nearby trajectories with generic initial conditions will synchronize exponentially fast with trajectories of the SSM-reduced dynamics. More generally, the SSM $\mathcal{W}(E_{j})$ is helpful in nonlinear modal identification since its reduced dynamics are the nonlinear dynamics associated with the $j$-th mode. Yet, the open-source data-driven toolbox, SSMLearn \cite{SSMLearn}, is currently only capable of identifying the nonlinear dynamics of the slowest mode, $\mathcal{W}(E_{1})$. In this work, we will extend this capability to learn the nonlinear dynamics of $\mathcal{W}(E_{j})$ for $j>1$ from data.

For $\epsilon>0$, under condition \eqref{eq:nonresonance}, $\mathcal{W}(E_{\vec{l}})$ smoothly persists \cite{Haro2006,Haller2016}. As discussed in Section \ref{subsection:SSMbasedForcedPredictions}, this enables us to use an unperturbed SSM, $\mathcal{W}(E_{\vec{l}})$, of the autonomous limit as the zeroth-order approximation of the perturbed SSM, $\mathcal{W}_{\epsilon}(E_{\vec{l}})$. We consider lightly damped systems forced at resonance, which is of practical interest in structural dynamics. Therefore, we have
\begin{equation}
     \mathrm{i} \Omega_{j} \approx \lambda_{i}, \quad j \in \{1,\dots,k\}, \quad i \in \{1,\dots,n\}.
    \label{eq:nearresonances}
\end{equation}
Hence, we define the set $\mathcal{R}$ of $d$ near-resonant eigenvalues as
\begin{equation}
     \mathcal{R} := \{ \lambda_{i}\in\text{Spect}\left(\mat{A}\right) :  \mathrm{i} \Omega_{j} \approx \lambda_{i}\},
    \label{eq:resonantforcing}
\end{equation}
and denote the corresponding resonant $d$-dimensional spectral subspace by $E_{\vec{l}}$. 

$\mathcal{W}(E_{\vec{l}})$ is the lowest-dimensional SSM that can be used to predict the resonant forced response \cite{Jain2022}. SSMLearn is currently capable of predicting forced responses for $ \mathcal{R} = \{\lambda_{1},\lambda_{2}\}$. In the upcoming sections, we remove this restriction on $\mathcal{R}$, and hence will be able to use SSMLearn to predict nonlinear dynamics under higher external resonances purely from unforced, decaying data. 
\section{Modeling Higher Modes on Spectral Submanifolds}
\label{section:method}
\subsection{Learning high-dimensional SSMs from decay data}
\subsubsection{Training data generation and processing}
\label{subsection:trainingdata}
To learn the nonlinear dynamics of $\mathcal{W}(E_{\vec{l}})$, we generate freely decaying trajectories whose initial conditions are expected to be close to this SSM. To this end, we apply an external force that resonates with the linear modes within the spectral subspace $E_{\vec{l}}$ and has a significant component aligned with the corresponding mode shapes. We then turn off the forcing and record free decay measurements. 

\begin{figure}
    \centering
    \includegraphics[width=0.8\linewidth]{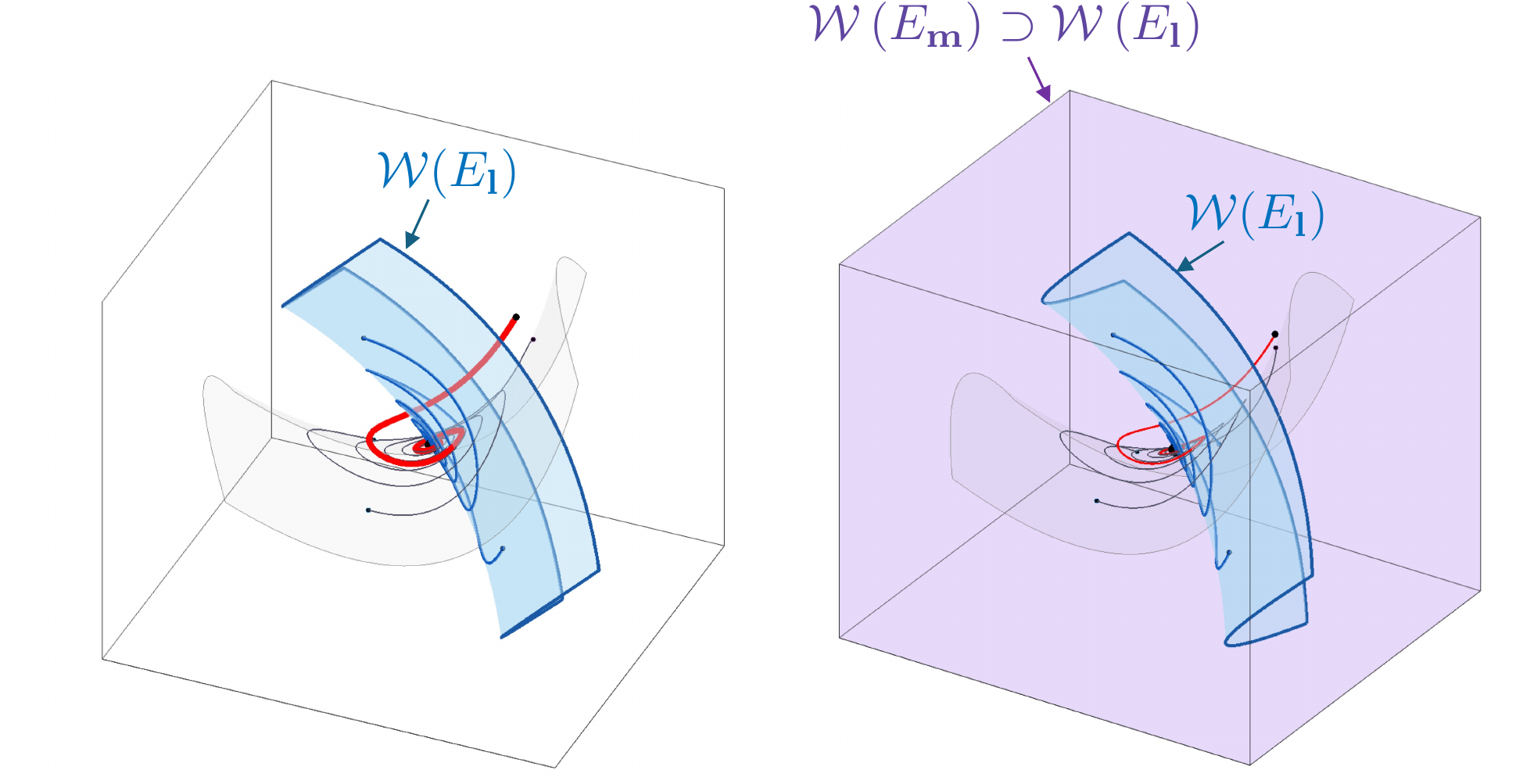}
    \caption{Sketch (a): In blue, the SSM $\mathcal{W}\left(E_{\vec{l}}\right)$ is an example of a non-normally-hyperbolic SSM. A trajectory (red) with generic initial conditions synchronizes with trajectories on a normally hyperbolic slow SSM (grey). Therefore, in general, we cannot directly learn such a $\mathcal{W}(E_{\vec{l}})$ from data. Sketch (b) shows that even though nearby trajectories do not remain aligned with $\mathcal{W}(E_{\vec{l}})$, they align closely with the larger-dimensional SSM $\mathcal{W}(E_{\vec{m}}) \supset \mathcal{W}(E_{\vec{l}})$, indicated in purple. We, therefore, extract $\mathcal{W}(E_{\vec{l}})$ as an SSM within $\mathcal{W}\left(E_{\vec{m}}\right)$.}
    \label{fig:NestedSSMs}
\end{figure}

 While $E_{\vec{l}}$ is selected to match the frequency content of the forcing, there may be additional modes as well that appear in the decaying signal after the forcing is turned off. For this reason, we may have to extend $E_{\vec{l}}$ to a larger spectral subspace $E_{\vec{m}}\supset E_{\vec{l}}$ with dimension $g>d$ and construct the SSM $\mathcal{W}(E_{\vec{m}})$. We illustrate this procedure in Fig. \ref{fig:NestedSSMs}. To determine $g$, we apply the Short-Time-Fourier-Transform (STFT) to the observables.  Although our training trajectories are generically off any primary SSM, they lie close to an SSM $\mathcal{W}(E_{\vec{m}})$ that is chosen to incorporate all oscillation frequencies with Power Spectral Densities (PSDs) above a noise floor. Quantitatively, we introduce the log-scale normalized PSD, \begin{equation}
    e(\omega_{k}) = 10 \log_{10} \left(\frac{\texttt{psd}(0,\omega_{k})}{\texttt{psd}_{\text{ref}}}\right)\quad [dB],
    \label{eq:PSD_dB}
\end{equation}
where $\texttt{psd}(0,\omega_{k})$ is the PSD of the frequency $\omega_{k}$ evaluated in the first measurement time window, and $\texttt{psd}_{\text{ref}} = \max_{\omega_{k}}\texttt{psd}(0,\omega_{k})$. Appendix \ref{Sec:AppendixA1} contains a review of the calculation of PSDs using STFT. A noise floor of $\bar{e} = -30\ dB$ guarantees accurate reduced models for all examples considered in this work. This means that we dismiss modeling oscillation frequencies whose PSDs are less than three orders of magnitude the PSD of dominant oscillation frequency. We define the set $\mathcal{L}$ corresponding to the $g$ oscillation frequencies with non-negligible PSDs as
\begin{equation}
\mathcal{L} = \{\lambda_{i}\in \text{Spect}(\mat{A}):\quad \text{Im}\lambda_{i}\approx \omega_{k},\quad e(\omega_{k}) > \bar{e} \},     \label{eq:noisefloor}
\end{equation}
and denote the corresponding $g$-dimensional spectral subspace by $E_{\vec{m}}$.

Our initial condition selection strategy ensures the activation of the oscillation frequencies in $\mathcal{R}$ \eqref{eq:resonantforcing}. Hence, we always have $\mathcal{L}\supseteq\mathcal{R}$ and $E_{\vec{m}}\supseteq {E}_{\vec{l}}$. The set $\mathcal{L}$ typically includes eigenvalues of some modes whose decay rates are weaker than modes modeled by $E_{\vec{l}}$. It would be theoretically ideal to select $E_{\vec{m}}$ to be a slow subspace, i.e., one that includes all  decaying modes up to the $l_{d/2}$-th mode. In that case, however, the targeted SSM, $\mathcal{W}(E_{\vec{l}})$, may have a small curvature along some eigenspaces (see \cite{Buza2021} for formal SSM curvature computations). As a result, the associated SSM coordinates would have a high noise-to-signal ratio in the data-driven context. By contrast, modeling $\mathcal{W}(E_{\vec{m}})$ as described above results in robust and accurate models.

%Moreover, in experiments, our knowledge is limited to measurements, which do not inform us of the modal hierarchy of the system.

\subsubsection{Domain-constrained regression}
\label{subsection:regression}
In this section, we discuss modeling $\mathcal{W}(E_{\vec{m}})$ from data. The first step is to project the data onto the tangent space, $T_{\vec{0}}\mathcal{W}(E_{\vec{m}})$, of $\mathcal{W}(E_{\vec{m}})$ at the $\vec{x}=\vec{0}$ fixed point. This tangent space is given by $T_{\vec{0}}\mathcal{W}(E_{\vec{m}}) = \text{range}\left[\mat{V}\right]$, where the columns of $\mat{V}$ are real and imaginary parts of right eigenvectors spanning $E_{\vec{m}}$. We therefore obtain the reduced coordinates, $\vec{p}$, of the SSM $\mathcal{W}(E_{\vec{m}})$ via the linear map,
\begin{equation}
    \vec{p} = \mat{W} \vec{x},\label{eq:projection}
\end{equation}
where the rows of the matrix $\mat{W}\in \mathbb{R}^{g\cross n}$ are real and imaginary parts of corresponding left eigenvectors, normalized such that $\mat{W}\mat{V}=\mat{I}_{g}$. In experiments, we use Whitney's embedding theorem \cite{whitney1944self} to seek an embedding of $\mathcal{W}(E_{\vec{m}})$ in the space of observables. If the number of observables is insufficient, we delay-embed $\mathcal{W}(E_{\vec{m}})$ \cite{Axas2023} invoking the Takens embedding theorem \cite{Takens1981}. 

We learn the geometry of 
$\mathcal{W}(E_{\vec{m}})$ as a graph over $T_{\vec{0}}\mathcal{W}(E_{\vec{m}})$.
SSMLearn \cite{SSMLearn} uses a polynomial model of order $q$,
\begin{equation}
    \mathcal{W}(E_{\vec{m}}) = \left\{\sum_{1\leq|\vec{\alpha}|\leq q} \vec{c}_{\vec{\alpha}} \vec{p}^{\vec{\alpha}}\ : \vec{p} \in \mathcal{U} \subset \mathbb{R}^{g}\right\},\quad \vec{c}_{\vec{\alpha}} \in \mathbb{R}^{n},\quad  \vec{\alpha} \in \mathbb{N}^{g},
    \label{eq:SSM-g-dim-geometry}
\end{equation}
where $\mathcal{U}$ is an open neighborhood of the origin, and we use the multi-index notation $\vec{p}^{\vec{\alpha}} = p^{\alpha_{1}} p^{\alpha_{2}} \ldots p^{\alpha_{g}}$ and $|\vec{\alpha}|=\alpha_{1}+\ldots+\alpha_{g}$. The coefficient vectors $\vec{c}_{\vec{\alpha}}$ are identified by direct regression. 

Next, we fit the reduced dynamics of $\mathcal{W}(E_{\vec{m}})$ to the available data. We avoid overfitting the reduced dynamics by introducing a domain-constrained regression technique. We rely on the energy distribution of the observables across the different normal coordinates, quantified using \eqref{eq:PSD_dB}. Specifically, if the normalized PSD $e(\omega_{k})$ of the oscillation frequency $\omega_{k}$ falls within $-30 < e(k) \leq -15$, this means that it has a relatively low PSD. This indicates a weak presence of the corresponding normal coordinates. We collect the indices associated with these modes, as labeled in $\vec{p}$, in a vector $\vec{w}$ and learn a constrained polynomial model for the reduced dynamics on $\mathcal{W}(E_{\vec{m}})$,
\begin{equation}
    \dot{\vec{p}} = \vec{r}\left(\vec{p}\right)= \sum_{\substack{1\leq|\vec{\alpha}|\leq r \\ \sum_{i} \vec{\alpha}_{w_{i}}\leq s}}\vec{r}_{\vec{\alpha}}\vec{p}^{\vec{\alpha}}, \quad \vec{r}_{\vec{\alpha}}\in\mathbb{R}^{g}, \quad s \leq r,
    \label{eq:constrainedregression}
\end{equation}
where $r$ is the polynomial order. The model \eqref{eq:constrainedregression} restricts the dependence on weakly activated normal coordinates to a low order $s$. We learn the vector coefficients $\vec{r}_{\vec{\alpha}}$ using direct regression. We show in the examples that constrained regression helps us avoid overfitting and thus yields accurate models. In all of our examples, we divide the data into a training dataset used for learning \eqref{eq:SSM-g-dim-geometry} and \eqref{eq:constrainedregression}, and a validation dataset. We use the latter to validate our SSM model $\mathcal{W}(E_{\vec{m}})$. Specifically, we use the Normalized Mean Trajectory Error (NMTE) \cite{Cenedese2022a},
    \begin{equation}
        \text{NMTE} = 100\frac{ \sum^{L}_{k=1} \lVert \vec{x}(t_{k}))-\vec{x}_{\text{pred}}(t_{k}))\rVert}{L||\vt{\underline{x}}{}{}||},
        \label{eq:NMTE}
    \end{equation}
    where $L$ is the number of observations made along the trajectory $\vec{x}(t)$, $\vec{x}_{\text{pred}}(t)$ is the predicted trajectory, and $\vt{\underline{x}}{}{}$ is a normalization vector. In this work, $\vt{\underline{x}}{}{}$ is the trajectory vector at the time sample where the maximum norm is reached, i.e., $\underset{k}{\text{max}}||\vec{x}(t_{k})||$. We judge the reduced model $\mathcal{W}(E_{\vec{m}})$ to be accurate if the NMTE error is less than 10\% on the validation set.

\subsection{Extracting higher-order SSMs}
\label{section:ssmextraction}
Here we further reduce the dynamics of a $(g>2)$ -dimensional SSM $\mathcal{W}(E_{\vec{m}})$. System \eqref{eq:constrainedregression} has a hyperbolic $\vec{x}=\vec{0}$ fixed point and a nonresonant linearization \eqref{eq:nonresonance}, since these conditions are fulfilled for the full system \eqref{eq:dynamical_system}. SSMs of \eqref{eq:constrainedregression} therefore exist, and we can locally compute them using Taylor expansions. Since we seek to compute $\mathcal{W}(E_{\vec{l}}) \subset \mathcal{W}(E_{\vec{m}})$, we select the modes associated with the spectral subspace $E_{\vec{l}}$ as master modes. The parametrization of this SSM, $\mathcal{W}(E_{\vec{l}})$, of \eqref{eq:constrainedregression} is of the form \cite{Jain2022}

\begin{equation}
    \vec{p} = \vec{w}(\vec{q}) = \sum_{|\vec{u}| \geq 1} \vec{h}_{\vec{u}} \vec{q}^{\vec{u}},\quad \vec{q} \in \mathbb{C}^{d},\quad \vec{u} \in \mathbb{N}^{d},\quad \vec{h}_{\vec{u}} \in \mathbb{C}^{g},    \label{eq:TaylorExpansionGeometry}
\end{equation}
where $\vec{q}\in\mathbb{C}^{d}$ are the reduced coordinates. Its reduced dynamics is of the form 
\begin{equation}
     \vec{\dot{q}} = \vec{n}(\vec{q}) = \sum_{|\vec{u}| \geq 1} \vec{v}_{\vec{u}} \vec{q}^{\vec{u}},\quad \vec{v}_{\vec{u}}\in \mathbb{C}^{d}.
    \label{eq:TaylorExpansionDynamics}
\end{equation}
To obtain the unknown coefficient vectors $\vec{h}_{\vec{u}}$ and $\vec{v}_{\vec{u}}$, we differentiate \eqref{eq:TaylorExpansionGeometry} in time, use $\eqref{eq:TaylorExpansionDynamics}$ and substitute in $\eqref{eq:constrainedregression}$. We then solve for $\vec{h}_{\vec{u}}$ and $\vec{v}_{\vec{u}}$ by choosing the normal form style parametrization
\cite{Jain2022,Breunung2018a}, which yields the simplest, nonlinear reduced model of the dynamics on the $d$-dimensional SSM $\mathcal{W}(E_{\vec{l}})$. We perform this computation using the open source package SSMTool \cite{SSMTool}. Finally, to obtain $\mathcal{W}(E_{\vec{l}})$, we substitute \eqref{eq:TaylorExpansionGeometry} in \eqref{eq:SSM-g-dim-geometry}, 
\begin{equation}
\mathcal{W}(E_{\vec{l}}) = \left\{\sum_{\vec{\alpha}}\vec{c}_{\vec{\alpha}}\left(\vec{w}\left(\vec{q}\right)\right)^{\vec{\alpha}}\ : \vec{q} \ \in \mathcal{V} \subset \mathbb{C}^{d}\right\},   \label{eq:SSMgometry}
\end{equation}
where $\mathcal{V}$ is an open neighborhood of the origin. Although not needed in this work, we can also compute Padé approximants \cite{Kaszas2025} instead of Taylor expansions which provides  $\mathcal{W}(E_{\vec{l}})$ models that are valid on larger domains.

Training trajectories have to be graphs over $T_{\vec{0}}\mathcal{W}(E_{\vec{m}})$ in order for \eqref{eq:projection} and the mapping \eqref{eq:SSM-g-dim-geometry} to be applicable. Training trajectories, however, can feature folds over any lower-dimensional tangent space, e.g., $T_{\vec{0}}\mathcal{W}(E_{\vec{l}})$, as long as they are graphs over 
$ T_{\vec{0}}\mathcal{W}(E_{\vec{m}}) \supset  T_{\vec{0}}\mathcal{W}(E_{\vec{l}})$. 

\subsection{SSM-based forced predictions}
\label{subsection:SSMbasedForcedPredictions}
We now use the SSM $\mathcal{W}(E_{\vec{l}})$ to predict the forced response of system \eqref{eq:dynamical_system} for $\epsilon>0$ based solely on unforced data. First, thanks to its smooth persistence, we seek the leading-order $\mathcal{O}(\epsilon)$ time-dependent perturbation of the reduced dynamics \eqref{eq:constrainedregression} of $\mathcal{W}(E_{\vec{m}})$ \cite{Jain2022}, 
\begin{equation}
    \vec{\dot{p}} = \vec{r}(\vec{p}) + \epsilon \vec{r}_{1}(\vec{\Omega} t) + \mathcal{O}\left(\epsilon |\vec{p}|,\epsilon^{2}\right).    \label{eq:perturbedgdimdynamics}
\end{equation}
Depending on the problem, we can either compute the contribution $\vec{r}_{1}$ or efficiently calibrate it from the data. In the full phase-space of a numerical model, we have $\vec{r}_{1} = \mat{W} \vec{f}_{1}(\vec{\Omega} t)$, where $\mat{W} \in \mathbb{R}^{g\cross n}$ are left eigenvectors of $\mat{A}$. Although not needed in any of our examples, a time-dependent correction to the geometry of $\mathcal{W}_{\epsilon}(E_{\vec{m}})$ can also be computed.

\begin{figure}
    \centering
    \includegraphics[width=0.5\linewidth]{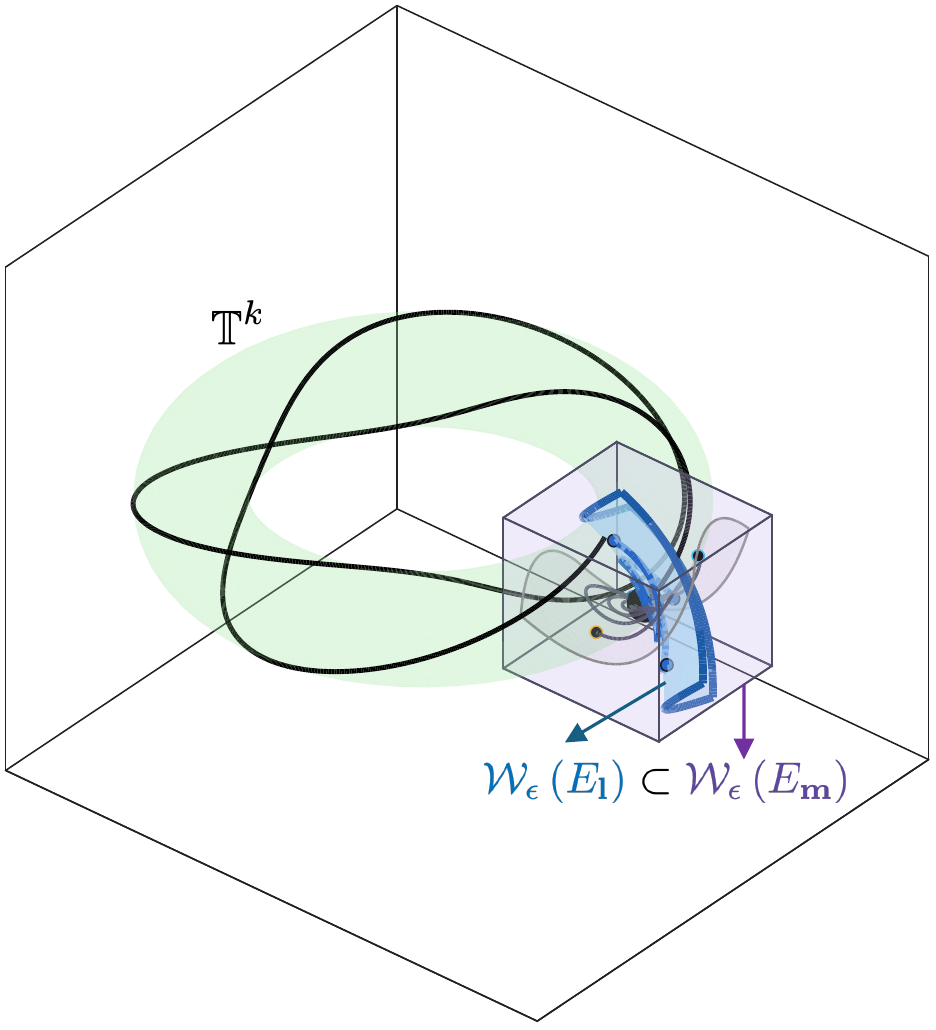}
    \caption{The SSMs inherit the quasi-periodicity of the forcing for $\epsilon>0$. Leading-order time-dependent corrections to the resonant SSM $\mathcal{W}_{\epsilon}(E_{\vec{l}})$ are given by \eqref{eq:pertubedddimensionalgeometry} and \eqref{eq:pertubedddimensionaldynamics}, and are computed by imposing invariance in \eqref{eq:perturbedgdimdynamics}. Since the SSMs are quasi-periodic, the sketch only shows a single snapshot along the steady-state. In all upcoming examples, we obtained accurate predictions by accounting for the  time-varying geometry  \eqref{eq:pertubedddimensionalgeometry} of $\mathcal{W}_{\epsilon}(E_{\vec{l}})$ (blue) inside a constant, time-invariant geometry of $\mathcal{W}_{\epsilon}(E_{\vec{m}})$ (purple).}    \label{fig:torussketch}
\end{figure}

We now compute the perturbed lower-dimensional SSM $\mathcal{W}_{\epsilon}(E_{\vec{l}})\subset \mathcal{W}_{\epsilon}(E_{\vec{m}})$. The geometric picture is sketched in Fig. \ref{fig:torussketch}. The $\mathcal{O}(\epsilon)$ time-dependent perturbations of \eqref{eq:TaylorExpansionGeometry} and \eqref{eq:TaylorExpansionDynamics} are of the form 
\begin{equation}
    \vec{p} = \vec{w}(\vec{q}) + \epsilon \vec{z}(\vec{q},\vec{\Omega} t) + \mathcal{O}\left(\epsilon^{2}\right),\quad \vec{z}:\mathbb{C}^{d}\cross \mathbb{T}^{k} \rightarrow \mathbb{R}^{g},
    \label{eq:perturbed_geometry}
\end{equation}
and 
\begin{equation}
    \dot{\vec{q}} = \vec{n}(\vec{q}) + \epsilon \vec{s}(\vec{q},\vec{\Omega} t) + \mathcal{O}\left(\epsilon^{2}\right),\quad \vec{s}:\mathbb{C}^{d}\cross \mathbb{T}^{k} \rightarrow \mathbb{C}^{d}.
    \label{eq:perturbed_dynamics}
\end{equation}
We use Taylor-Fourier expansions to write \cite{Haller2016,Jain2022} 
\begin{equation}
    \vec{z}(\vec{q},\vec{\Omega} t) = \sum_{\vec{u}\in\mathbb{N}^{d}} \sum_{\vec{\kappa}\in\mathbb{Z}^{k}} \vec{z}_{\vec{u},\vec{\kappa}} e^{\mathrm{i}<\vec{\kappa},\vec{\Omega} t>} \vec{q}^{\vec{u}},
    \label{eq:pertubedddimensionalgeometry}
\end{equation}
and
\begin{equation}
    \vec{s}(\vec{q},\vec{\Omega} t) = \sum_{\vec{u}\in\mathbb{N}^{d}} \sum_{\vec{\kappa}\in\mathbb{Z}^{k}} \vec{s}_{\vec{u},\vec{\kappa}} e^{\mathrm{i}<\vec{\kappa},\vec{\Omega} t>} \vec{q}^{\vec{u}}. 
    \label{eq:pertubedddimensionaldynamics}
\end{equation}

The cohomological equation \cite{Thurnher2024} for the coefficient vectors in \eqref{eq:pertubedddimensionalgeometry} and \eqref{eq:pertubedddimensionaldynamics} are obtained by substituting \eqref{eq:pertubedddimensionalgeometry} in  \eqref{eq:perturbed_geometry}, then differentiating \eqref{eq:perturbed_geometry} in time and using \eqref{eq:perturbed_dynamics} and \eqref{eq:pertubedddimensionaldynamics}. We perform this computation using SSMTool \cite{SSMTool}. The leading-order geometry of $\mathcal{W}_{\epsilon}(E_{\vec{l}})$ is finally given by substituting \eqref{eq:perturbed_geometry} in the polynomial model of \eqref{eq:SSM-g-dim-geometry}, which yields
\begin{equation}
\mathcal{W}_{\epsilon}(E_{\vec{l}}) = \left\{\sum_{\vec{\alpha}}\vec{c}_{\vec{\alpha}}\left(\vec{w}\left(\vec{q}\right) + \epsilon \vec{z}\left(\vec{q},\vec{\Omega} t\right) \right)^{\vec{\alpha}}\ : \vec{q} \ \in \mathcal{V} \subset \mathbb{C}^{d},\ \vec{\Omega}t \in \mathbb{T}^{k}\right\}.
\label{eq:perturbedgeometryfullspace}
\end{equation}
Equations \eqref{eq:perturbed_dynamics} and \eqref{eq:perturbedgeometryfullspace} express the reduced dynamics and the geometry of the SSM $\mathcal{W}_{\epsilon}(E_{\vec{l}})$. We use $\mathcal{W}_{\epsilon}(E_{\vec{l}})$ to make predictions for resonant quasi-periodic forcing with frequencies in the set $\mathcal{R}$ defined in Eq. \eqref{eq:resonantforcing}.

    \section{Examples}
    \label{section:Examples}

\subsection{Example 1: Intermediate SSMs in oscillator chain}
\begin{figure}
    \centering
    \includegraphics[width=0.5\linewidth]{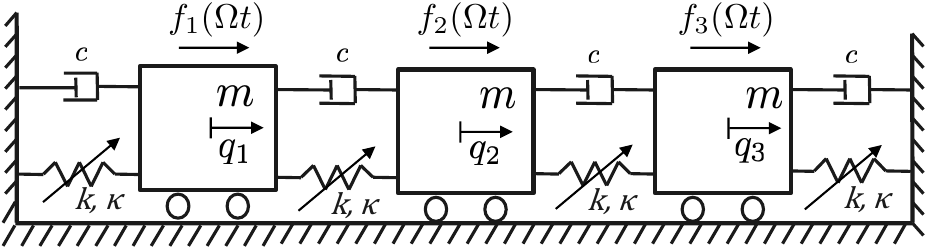}
    \caption{Sketch of oscillator chain  (example 1)}
    \label{fig:toysketch}
\end{figure}
Our first example is an oscillator chain consisting of three masses, as shown in Fig. \ref{fig:toysketch}.  Cubic and linear springs couple the masses and the linear dashpots provide damping. The parameters are $m=1$ [Kg], $c=0.01$ [N$\cdot$s/m], $k=1$ [N/m] and $\kappa=0.5$ [N/m$^{3}$], where $k$ and $\kappa$ are the stiffness coefficients of the linear and cubic springs, respectively. Linearized around the rest position, the eigenvalues of the system are

\begin{equation}
    \lambda_{1,2} = -0.0017\pm 0.7654 \mathrm{i}, \qquad \lambda_{3,4} = -0.0075\pm 1.4142 \mathrm{i}, \qquad \lambda_{5,6} = -0.0159\pm 1.8477 \mathrm{i}.
\label{eq:toy_eigenvalues}
\end{equation} Generic trajectories of this autonomous system will synchronize with the slowest SSM $\mathcal{W}(E_{1})$. Such 2D slowest SSMs have been modeled  in several examples in the library of SSMLearn \cite{SSMLearn}. The reduced dynamics on $\mathcal{W}(E_{1})$ are the nonlinear modal dynamics of mode 1. The SSM $\mathcal{W}_{\epsilon}(E_{1})$ can also be used to predict the response of the system under periodic forcing in resonance with the slow mode, i.e., for $\mathcal{R}=\{\lambda_{1}, \lambda_{2} \}$. 

Here, in contrast, we show how to identify the nonlinear modal properties of modes 2 and 3. Furthermore, we seek to predict the forced response due to a periodic forcing that targets each of these higher modes. 

\subsubsection{Intermediate nonlinear dynamics}
\begin{figure}[htbp]
    \centering    \begin{subfigure}[b]{0.45\textwidth}
        \centering
        \includegraphics[width=\textwidth]{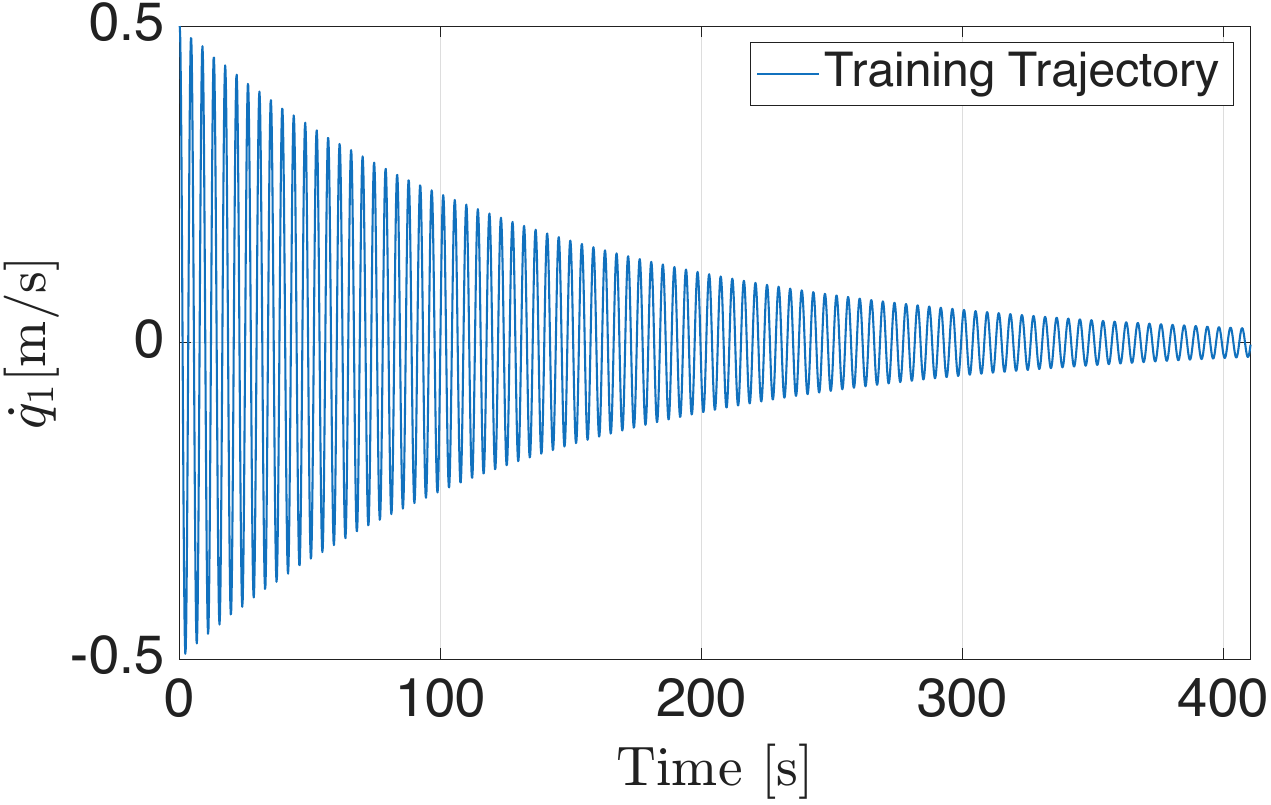}
        \caption{}
        \label{fig:ex1_TrainingDecay2ndMode}
    \end{subfigure}
    \hfill
    \begin{subfigure}[b]{0.45\textwidth}
        \centering
        \includegraphics[width=\textwidth]{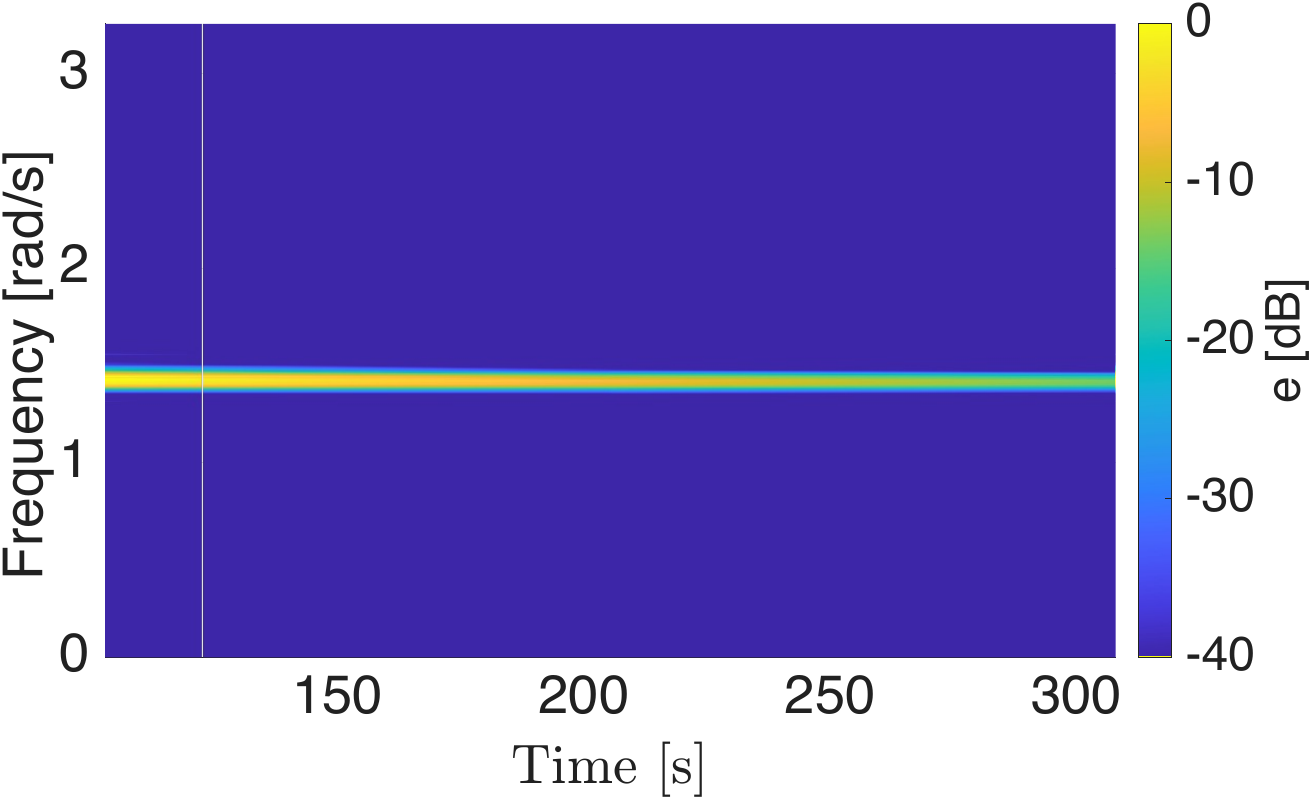}
        \caption{}
        \label{fig:Example1_TrainingSpectrogram_Intedmediate}
    \end{subfigure}
    \caption{The time series and spectrogram of the training trajectory used in the oscillator chain example (Fig. \ref{fig:toysketch}). The results plotted are for the velocity of the leftmost mass. Plot (a) shows its free decay. Plot (b) shows its spectrogram. The log-normalized PSD, $e$, is defined in \eqref{eq:PSD_dB}.}

\end{figure}

We aim to identify the reduced dynamics on $\mathcal{W}(E_{2})$ and predict the forced response for
\begin{equation}
    \epsilon \vec{f}_{1} (\Omega t) = \begin{bmatrix}
         0 & 0 & 0 & f & 0 & -f 
    \end{bmatrix}^{T} \cos \left(\Omega  t\right),
    \label{eq:ex1_2ndmodeforcing}
\end{equation}
where $\Omega \in [0.9\cdot\text{Im}\lambda_{3}\ \ 1.1\cdot\text{Im}\lambda_{3}]$. Hence, the set of resonant frequencies is $\mathcal{R} = \{\lambda_{3}, \lambda_{4}\}$ and the corresponding spectral subspace $E_{l}$ is the eigenspace $E_{2}$. We generate one trajectory for training and another for validation. The initial conditions for both trajectories are linear combinations of vectors that span $E_{2}$, which we select to be 
\begin{equation}
   \begin{bmatrix}
       \vec{v}_{3} & \vec{v}_{4}
   \end{bmatrix} = \begin{bmatrix}
        0.50 & -0.01 & -0.5 & 1 & 0.01 & -1 \\
        -1 & 0 & 1 & 1 & -0.01 & -1 
    \end{bmatrix} ^{T}  .
\end{equation}
Figure \ref{fig:ex1_TrainingDecay2ndMode} shows the free decay time response of $\dot{q}_{1}$. Its spectrogram, shown in Fig. \ref{fig:Example1_TrainingSpectrogram_Intedmediate}, reveals the presence of the nonlinear oscillation frequency related to $\lambda_{3,4}$. The PSD of the oscillation frequency of the first, slowest mode is far below the noise floor, hence we have $\mathcal{L}= \mathcal{R} = \{\lambda_{3},\lambda_{4}\}$. The whole trajectory is close to the SSM $\mathcal{W}(E_{2})$ which we therefore learn directly from this trajectory. 

 To learn $\mathcal{W}(E_{2})$, it is sufficient to use 126 equally-spaced time samples of the training trajectory, i.e., a time resolution of $\Delta t = 3.20$ [s]. We project the training data onto $ T_{\vec{0}}\mathcal{W}(E_{2})$ using the dual basis $\mat{W}$ constructed from the corresponding left eigenvectors. Next, we learn a cubic model for the geometry and reduced dynamics of $\mathcal{W}(E_{2})$ using direct regression. The extended normal form dynamics read
 \begin{align}
    \dot{\rho} &= - 0.0075\rho + 7.65\times10^{-5}\rho^{3}  - 5.46\times10^{-6}\rho^{5} + \mathcal{O}\left(\rho^{6} \right), \\
   \dot{\theta} &= 1.4142 + 0.0667\rho^{2} - 0.0045\rho^{4} + \mathcal{O}\left(\rho^{6} \right). 
    \label{eq:Ex1:2ndModeNFDynamics}
\end{align}

\begin{figure}[htbp]
    \centering    \begin{subfigure}[b]{0.45\textwidth}
        \centering
        \includegraphics[width=\textwidth]{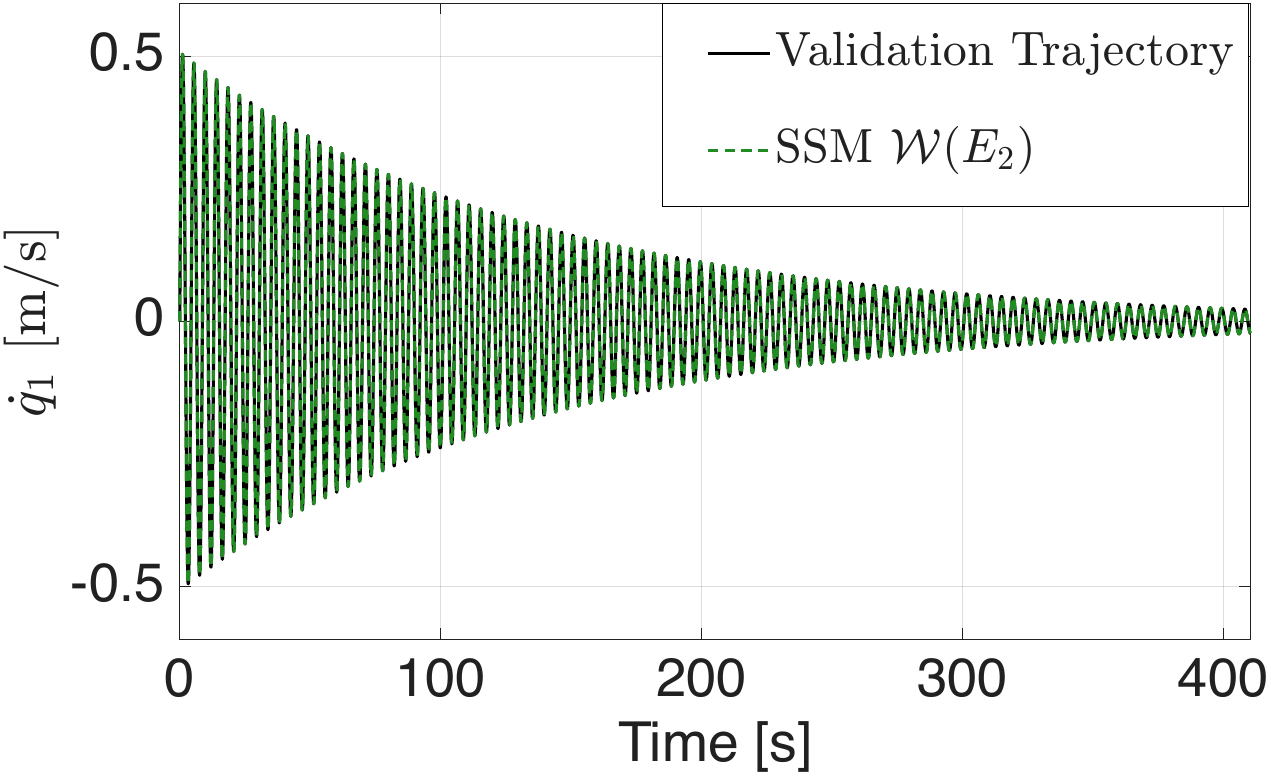}
        \caption{}
        \label{fig:ex1_ValidationIntermediate}
    \end{subfigure}
    \hfill
    \begin{subfigure}[b]{0.45\textwidth}
        \centering
        \includegraphics[width=\textwidth]{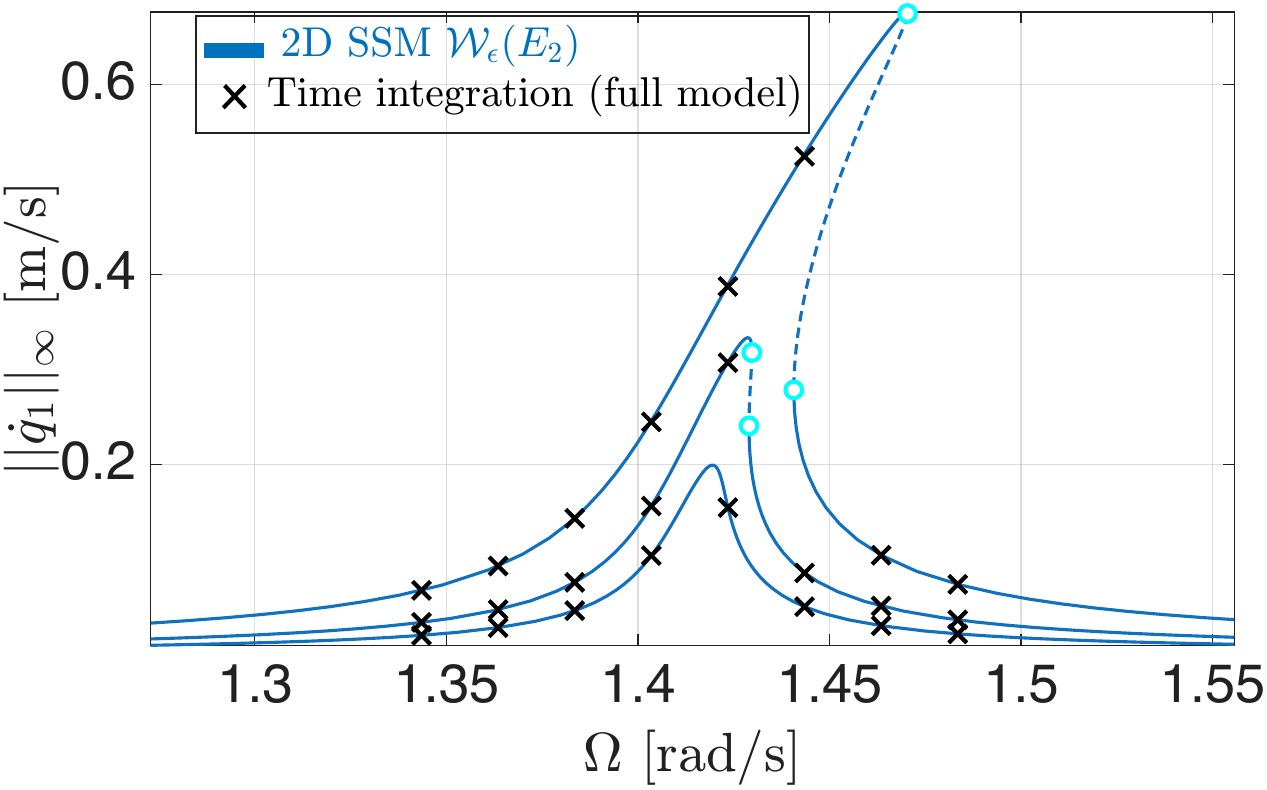}
        \caption{}
        \label{fig:ex1_2ndModeFRFs}
    \end{subfigure}
    \caption{The plots show predictive performance of the intermediate SSM $\mathcal{W}(E_{2})$ learned from data  in the oscillator chain example in Fig. \ref{fig:toysketch}. The velocity of the leftmost mass in plotted on the $y$-axis in both plots. Plot (a) shows the prediction of the freely decaying validation trajectory, whose NMTE error is $0.02\%$. Plot (b) shows our FRC predictions for forcing parameters $f = \{3, 5,10\} [mN]$. Solid blue lines show stable periodic orbits and dashed blue lines show unstable ones. Cyan circles mark saddle-node bifurcations.}

\end{figure}

We validate our $\mathcal{W}(E_{2})$ SSM by predicting the test trajectory. Figure \ref{fig:ex1_ValidationIntermediate} shows an accurate prediction, with an NMTE error = 0.02$\%$. Next, we use the time-dependent perturbed SSM $\mathcal{W}_{\epsilon}(E_{2})$ to predict the forced responses. The forcing parameter $f$ in \eqref{eq:ex1_2ndmodeforcing} has values $f = \{3, 5,10\} [mN]$. The time-dependent correction to the reduced dynamics is $\vec{r}(\Omega t) = \mat{W}\vec{f}_{1}(\Omega t)$, where $\mat{W}$ consists of the corresponding left eigenvectors. We compute the Frequency Response Curves (FRCs) using COCO continuation toolbox \cite{Dankowicz2013}. Figure \ref{fig:ex1_2ndModeFRFs} shows our accurate predictions of the FRCs using $\mathcal{W}_{\epsilon}(E_{2})$, validated against time integration of the full model.

\subsubsection{Fast nonlinear dynamics}
\begin{figure}[htbp]
    \centering    \begin{subfigure}[b]{0.45\textwidth}
        \centering
        \includegraphics[width=\textwidth]{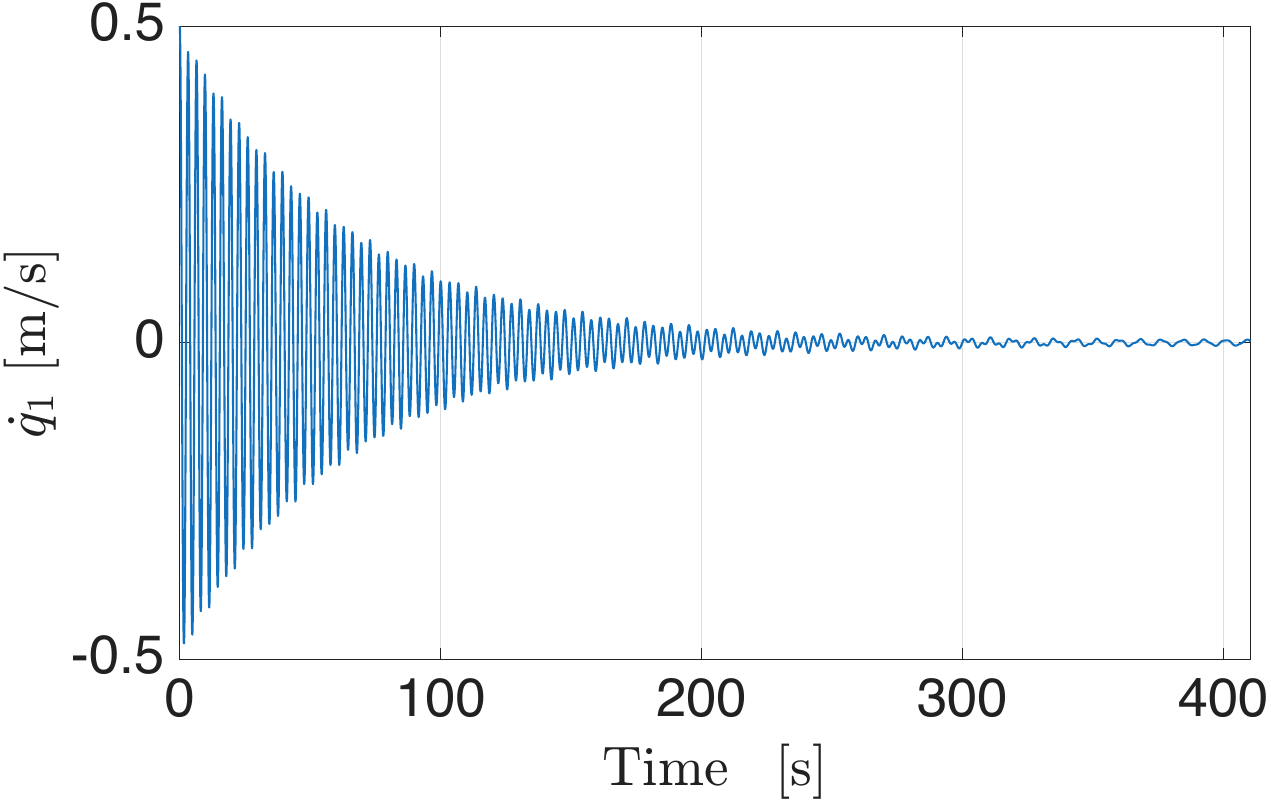}
        \caption{}
        \label{fig:ex1_TrainingDecay3rdMode}
    \end{subfigure}
    \hfill
    \begin{subfigure}[b]{0.45\textwidth}
        \centering
        \includegraphics[width=\textwidth]{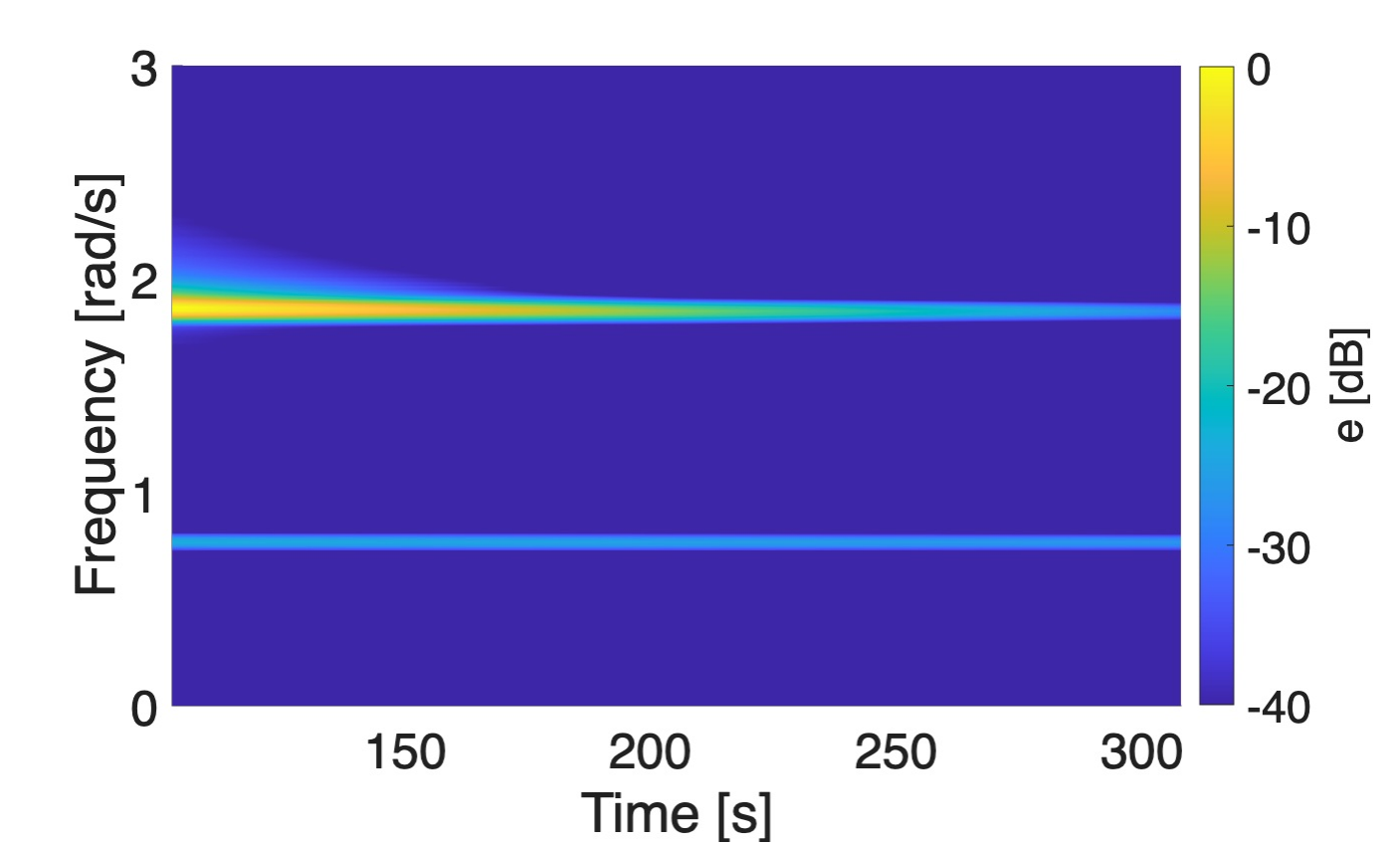}
        \caption{}
        \label{fig:Example1_TrainingSpectrogram}
    \end{subfigure}
    \caption{The time series and spectrogram of the training trajectory used for learning mode 3 of the oscillator chain in Fig. \ref{fig:toysketch}. Plot (a) show the free decay training response of the velocity of the leftmost mass. Plot (b) shows the spectrogram of the same measurement, where $e$ is defined in \eqref{eq:PSD_dB}.}

\end{figure}

We now seek to model the nonlinear dynamics of mode 3, which are given by the reduced dynamics on $\mathcal{W}(E_{3})$. We will also consider resonant periodic forcing of the form
\begin{equation}
    \epsilon \vec{f}_{1} (\Omega t) = \begin{bmatrix}
         0 & 0 & 0 & f & 0 & f 
    \end{bmatrix}^{T} \cos \left(\Omega  t\right),
    \label{eq:ex1_3rdModeForcing}
\end{equation}
where $\Omega \in \left[0.9\cdot\text{Im}\lambda_{5}\ 1.1\cdot\text{Im}\lambda_{5} \right]$. Hence, the set of resonant frequencies is $\mathcal{R}=\{\lambda_{5},\lambda_{6}\}$ and the corresponding spectral subspace $E_{l}$ is the eigenspace $E_{3}$. We generate one trajectory for training and another for validation. The initial conditions for both trajectories are linear combinations of vectors that span $E_{3}$, which we select to be
\begin{equation}
   \begin{bmatrix}
       \vec{v}_{5} & \vec{v}_{6}
   \end{bmatrix} = \begin{bmatrix}
        0.29 & -0.42 & 0.3 & 1 & -1.41 & 0.99 \\
        -0.71 & 1 & -0.71 & 0.71 & -1.02 & 0.72 
    \end{bmatrix} ^{T}  .
\end{equation}
Figure \ref{fig:ex1_TrainingDecay3rdMode} shows the free decay time response of $\dot{q}_{1}$. Its spectrogram, shown in Fig. \ref{fig:Example1_TrainingSpectrogram}, indicates a dominant presence of the nonlinear oscillation frequency related to $\lambda_{5,6}$. Furthermore, it shows a relatively weaker presence of the oscillation frequency corresponding to $\lambda_{1,2}$. On the other hand, the oscillation frequency related to $\lambda_{3,4}$ is below the noise floor. This means we have $\mathcal{L}=\{\lambda_{1,2}, \lambda_{3,4} \}$. Therefore, we first learn a 4D SSM, $\mathcal{W}(E_{\vec{m}}) = \mathcal{W}(E_{[1\ 3]}) \supset \mathcal{W}(E_{3})$.

\begin{figure}[htbp]
    \centering    \begin{subfigure}[b]{0.45\textwidth}
        \centering
        \includegraphics[width=\textwidth]{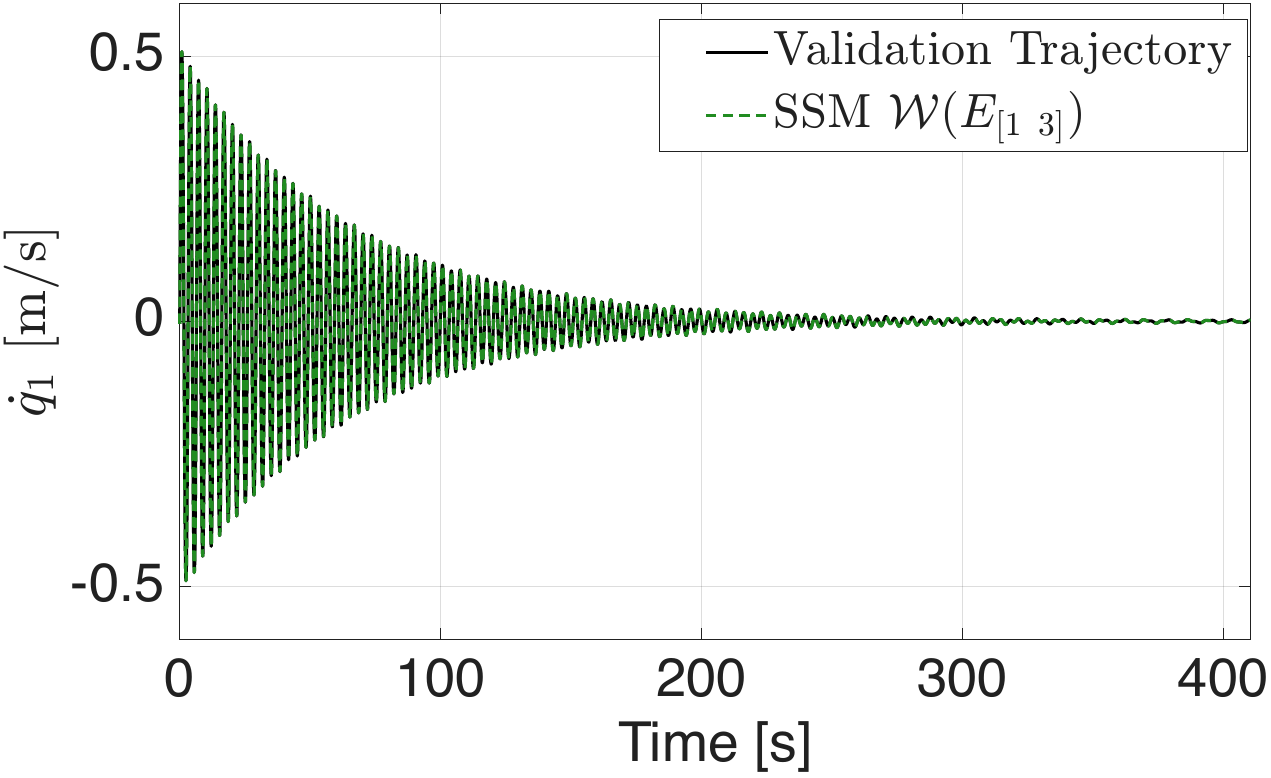}
        \caption{}
        \label{fig:ex1_ValidationFast}
    \end{subfigure}
    \hfill
    \begin{subfigure}[b]{0.45\textwidth}
        \centering
        \includegraphics[width=\textwidth]{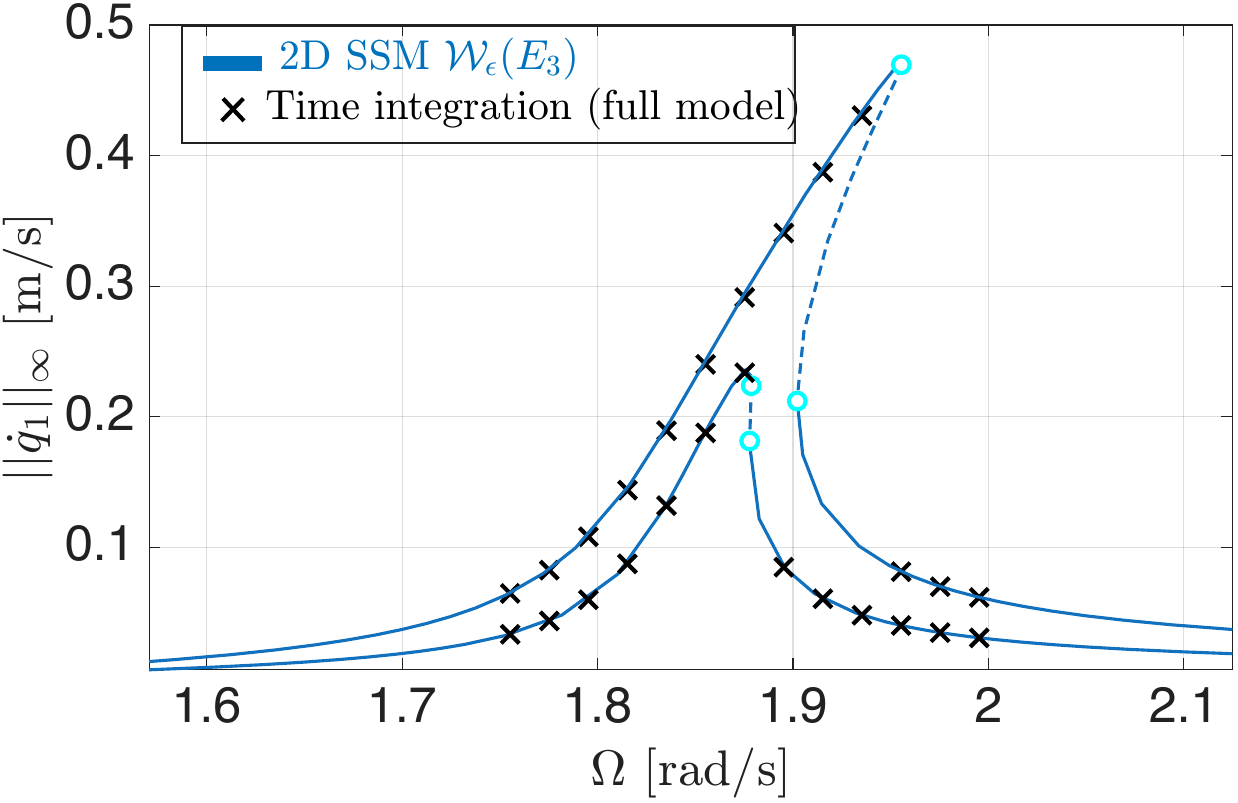}
        \caption{}
        \label{fig:ex1_3ndModeFRFs}
    \end{subfigure}
    \caption{The plots show the highly accurate predictive performance of the fast SSM $\mathcal{W}(E_{3})$ of the oscillator chain in Fig. \ref{fig:toysketch}. The velocity of the leftmost mass in plotted on the y-axis in both plots. Plot (a) shows the prediction of the freely decaying validation trajectory, whose NMTE error is $0.06\%$. Plot (b) shows our FRC predictions for forcing parameters $f=\{15,30\}[mN]$. Cyan circles mark saddle-node bifurcations where the periodic orbit changes its stability type.}

\end{figure}

To learn $\mathcal{W}(E_{[1\ 3]})$, it is sufficient to use 126 equally-spaced time samples of the training trajectory, i.e., a time resolution of $\Delta t = 3.20$ [s]. We project the training data onto $ T_{\vec{0}}\mathcal{W}(E_{[1\ 3]})$ using the dual basis $\mat{W}$ constructed from the corresponding left eigenvectors. Next, we learn a cubic model for the geometry of $\mathcal{W}(E_{[1\ 3]})$. Since $-30< e(\omega_{k})\leq -15$, we use constrained regression \eqref{eq:constrainedregression} to learn a cubic model for the reduced dynamics, while restricting the dependence on the slow normal coordinates to a linear dependence. We validate our model by predicting the test trajectory, whose NMTE error is $0.06\%$ and is plotted in Fig. \ref{fig:ex1_ValidationFast}.

We then extract $\mathcal{W}(E_{3}) \subset \mathcal{W}(E_{[1\ 3]})$ as described in Section \ref{section:ssmextraction} using SSMTool. The reduced extended normal form dynamics on $\mathcal{W}(E_{3})$ are
\begin{align}
   \dot{\rho} &= - 0.0159\rho - 2.0447\times 10^{-4}\rho^{3} + 1.5205\times10^{-4}\rho^{5} + \mathcal{O}\left(\rho^{6} \right), \\
 \dot{\theta} &=1.8478 + 0.2701\rho^{2} - 0.0503\rho^{4} + \mathcal{O}\left(\rho^{6} \right)
   \label{eq:ex1_normalform3rdMode}.
\end{align}
We then use the time-dependent SSM $\mathcal{W}_{\epsilon}(E_{3})$ to make forced predictions. The forcing parameter in \eqref{eq:ex1_3rdModeForcing} has values $f=\{15,30\}[mN]$. Figure \ref{fig:ex1_3ndModeFRFs} demonstrates the accuracy of our FRC predictions using $\mathcal{W}_{\epsilon}(E_{3})$.

\subsection{Example 2: SSMs in a von Kármán beam oscillations}
As a second example, we consider simulation data from a finite-element model of a nonlinear beam \cite{Jain2018}. For moderate rotations of the cross-sections, we model the strain-displacement relation using the von Kármán assumption, 
\begin{equation}
    \epsilon_{11} = u^{'}(x) + \frac{1}{2}\left(w^{'}(x)\right)^{2} - zw^{''}(x),
\end{equation}
where $x$ is the coordinate along the center line of the beam. The axial, transversal, and rotational displacement fields are $u$, $w$ and $w^{'}$, respectively. The distance from the centerline is denoted by $z$. References \cite{Cenedese2022a,Axas2022,Axas2023,Cenedese2024} all successfully identify the 2D slowest SSM from data. Here, in contrast, we learn 2D and 4D intermediate SSMs, reveal their nonlinear dynamics, and use them to make resonant forcing predictions. The strategy followed here is particularly useful for non-intrusive modeling of SSMs from finite-element simulations \cite{Cenedese2024,Morsy2025}. 

\begin{figure}[htbp]
    \centering    \begin{subfigure}[c]{0.35\textwidth}
        \centering
        \hspace*{1em}\includegraphics[width=\textwidth]{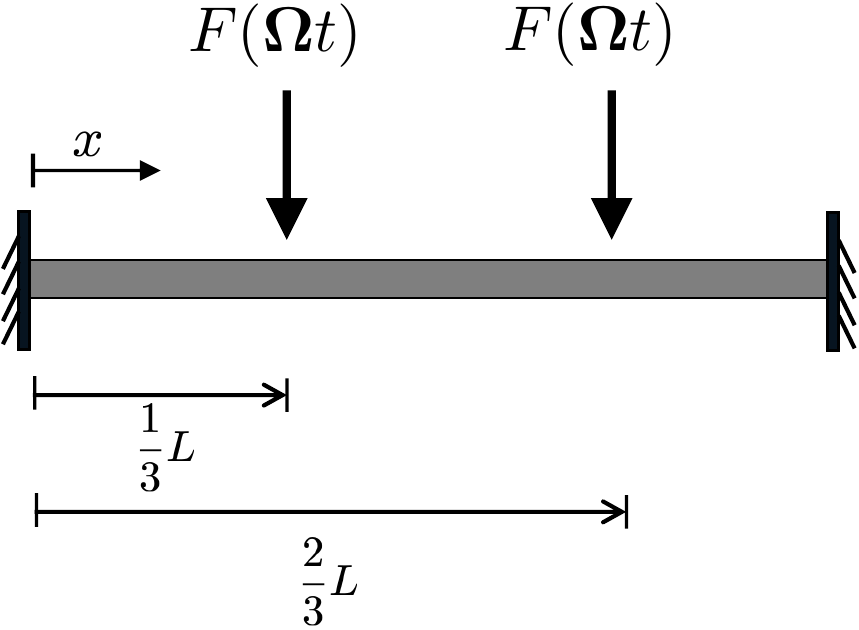}
        \caption{}
        \label{fig:VKBeam5thMode_Forcing}
    \end{subfigure}
    \hfill
  \begin{subfigure}[c]{0.48\textwidth}
    \centering
        \includegraphics[width=0.8\linewidth]{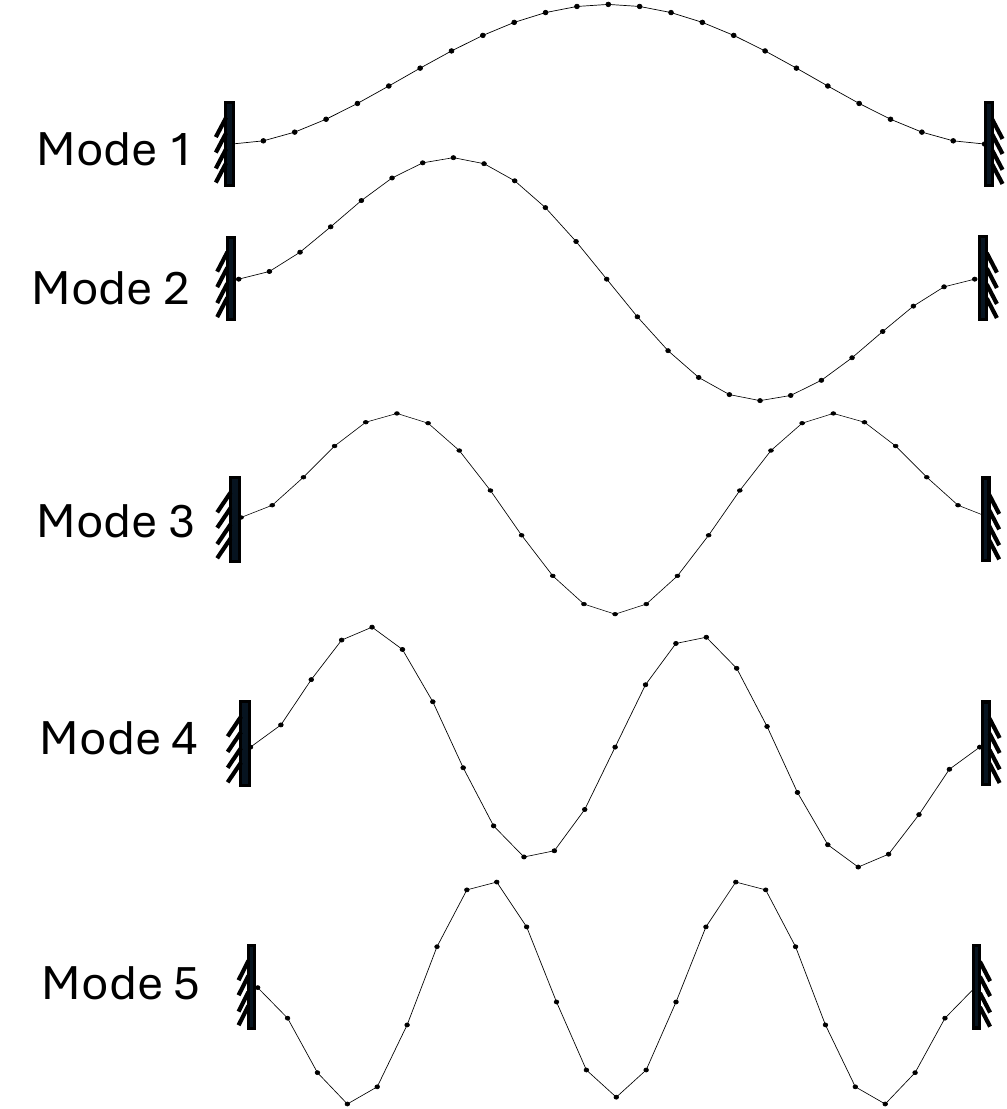}
        \caption{}
        \label{fig:VKBeam_ModeShapes}
    
  \end{subfigure}
    \caption{Sketch (a) shows the time-dependent forcing applied to the von Kármán beam in Example 2. Plot (b) shows its first five linear mode shapes.}

\end{figure}

Figure \ref{fig:VKBeam5thMode_Forcing} shows the clamped planar beam. The beam is clamped on both sides and discretized using 24 elements using YetAnotherFECode \cite{yetanotherfecode}, resulting in 69 generalized coordinates and a phase space of dimension $n=138$. This spatial discretization ensures the convergence of the linear properties of the first five bending modes. To ensure reasonable damping across those modes, we use Rayleigh damping and assign a modal damping ratio of $0.3\%$ to modes 1 and 5. Fig. \ref{fig:VKBeam_ModeShapes} shows the linear mode shapes, whose corresponding eigenvalues we list in Table \ref{table:VKBeam_eigenvalues}. The beam has length $L$=1 [m] and a rectangular 5 [cm] x 2 [cm] cross-section. The material is  aluminum and is assumed linear elastic with a Young's modulus $E$ = 70 [GPa] and a density of 2,700 [$\text{Kg}/\text{m}^{3}$]. Figure \ref{fig:VKBeam5thMode_Forcing} shows time-dependent forces applied to the beam. As we show next, the proper choice of SSM-reduced model $\mathcal{W}(E_{\vec{l}})$ depends on the excitation frequencies. 
\begin{table}[]
   
    \centering
    \begin{tabular}{|c|c|}
\hline
Mode number & Eigenvalue        \\ \hline
1           & $-2.0 \pm 657.7 \mathrm{i}$ \\ \hline
2           & $-2.9 \pm 1813.0\mathrm{i}$ \\ \hline
3           & $-5.9 \pm 3554.3\mathrm{i}$ \\ \hline
4           & $-12.8 \pm 5875.8\mathrm{i}$ \\ \hline
5           & $-26.3 \pm 8778.3\mathrm{i}$ \\ \hline
\end{tabular}
      \caption{The first five eigenvalues of the linearized von Kármán beam (Fig. \ref{fig:VKBeam5thMode_Forcing}) at its equilibrium.}
      \label{table:VKBeam_eigenvalues}
\end{table}

\subsubsection{Higher periodic resonance}
\label{subsection:periodic_vkbeam}
\begin{figure}[htbp]
    \centering    \begin{subfigure}[b]{0.45\textwidth}
        \centering
        \includegraphics[width=\textwidth]{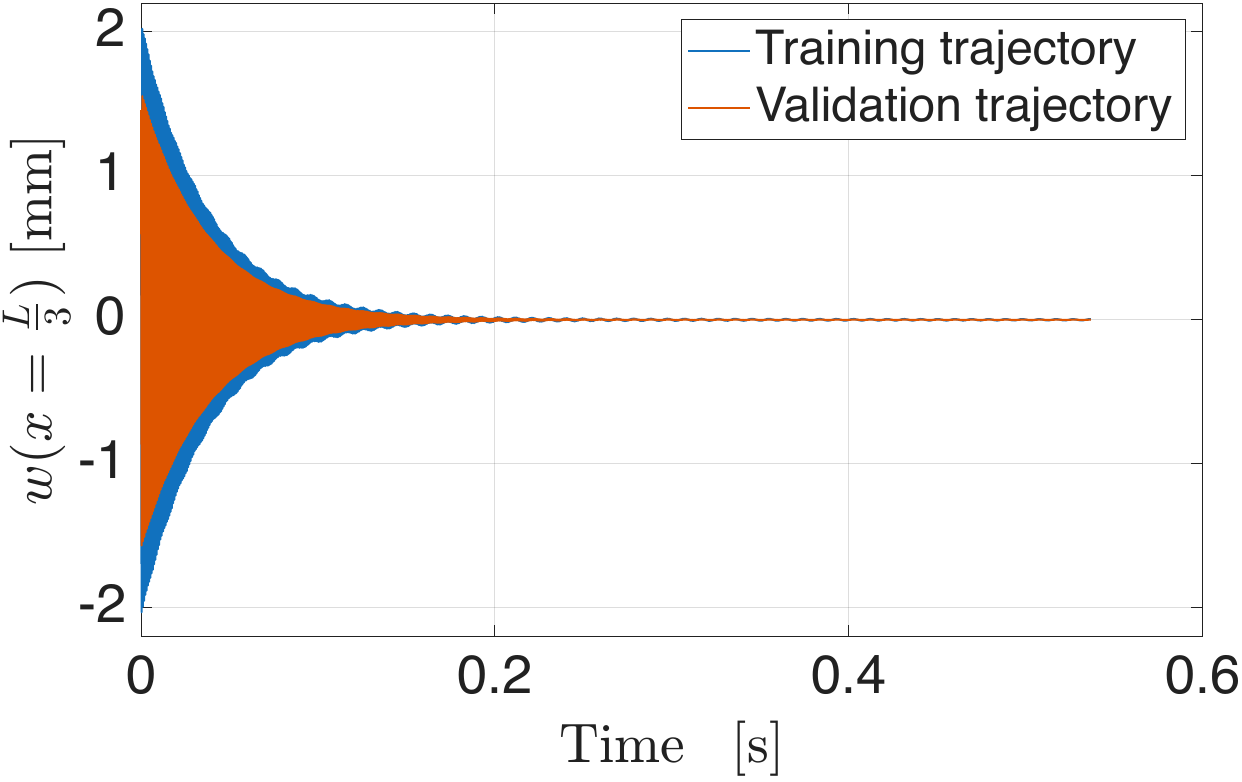}
        \caption{}
        \label{fig:VKBeam5thMode_FreeDecay}
    \end{subfigure}
    \hfill
    \begin{subfigure}[b]{0.45\textwidth}
        \centering
        \includegraphics[width=\textwidth]{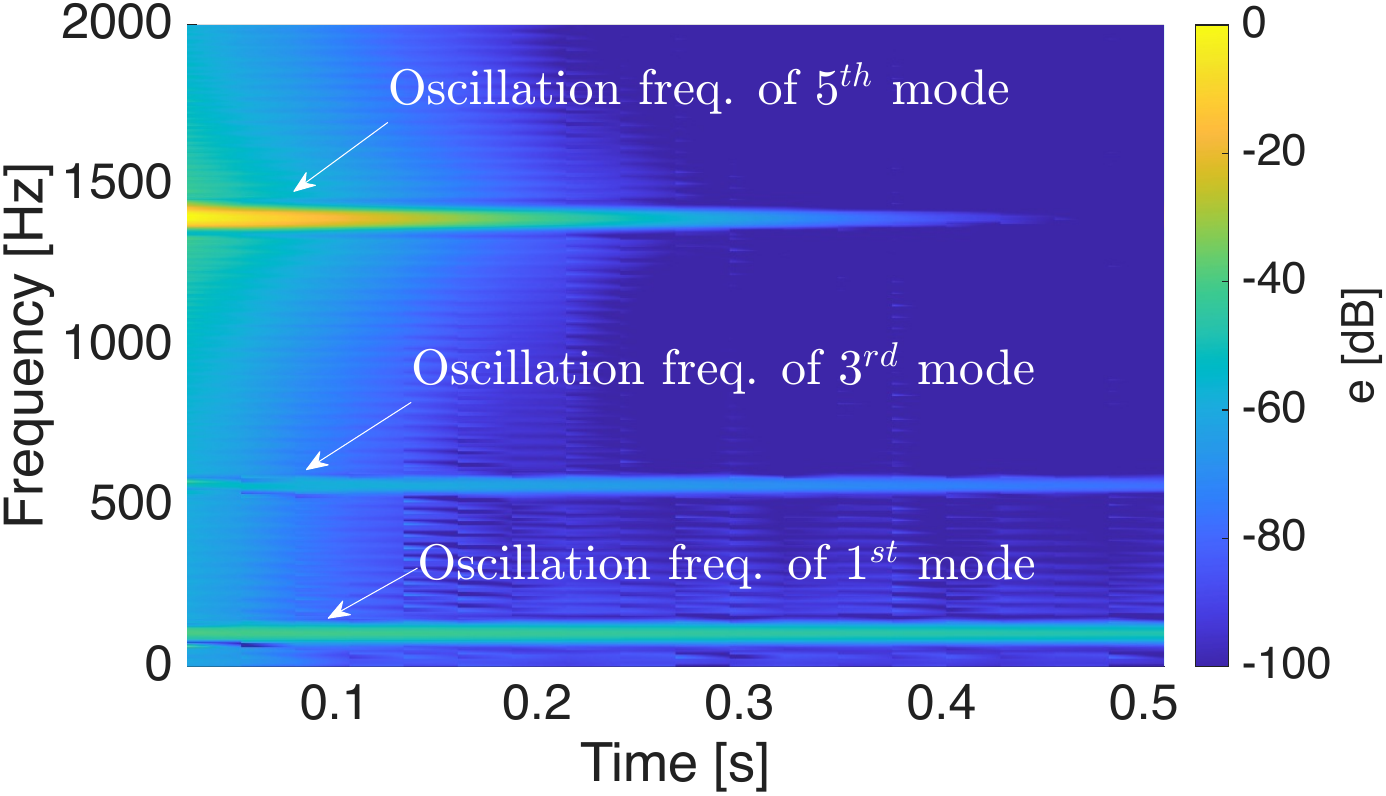}
        \caption{}
        \label{fig:VKBeam5thMode_Spectrogra}
    \end{subfigure}
    \caption{The time series and spectrogram of the trajectories used in the von Kármán beam (Example 2). Plot (a) shows the vertical displacement free decay response. Plot(b) shows the spectrogram of the training time series, where $e$ is defined in \eqref{eq:PSD_dB}.}

\end{figure}

First, we consider periodic forcing $F\left(\Omega t\right)=\epsilon \cos{\Omega t}$, where $\Omega = \left[0.9\cdot \text{Im}\lambda_{9}\ 1.1\cdot\text{Im}\lambda_{9} \right]$. Therefore, we have $\mathcal{R} = \{ \lambda_{9}, \lambda_{10}  \}$\eqref{eq:resonantforcing}, and we seek to identify the nonlinear dynamics of the associated mode, i.e., mode 5 modeled by $\mathcal{W}(E_{5})$. We generate a single, freely decaying trajectory for training and another for validation. The initial conditions for both are linear combinations of vectors that span $E_{5}$ , and the time resolution is $\Delta t=1\cross 10^{-5}$ [s]. Figure \ref{fig:VKBeam5thMode_FreeDecay} shows the time series of the vertical displacement at $x \ =\frac{L}{3}$ [m]. To determine the dimension of the SSM $\mathcal{W}(E_{\vec{m}})\supseteq \mathcal{W}(E_{5})$, we plot the spectrogram of this measurement in Fig. \ref{fig:VKBeam5thMode_Spectrogra}. The figure shows the presence of non-negligble oscillation frequencies for modes 1,3 and 5. Therefore, we have $\mathcal{L}=\{\lambda_{1},\lambda_{2},\lambda_{5},\lambda_{6},\lambda_{9},\lambda_{10}\}$. This means that the larger dimensional SSM we first seek to model is six-dimensional, i.e., $\mathcal{W}(E_{\vec{m}}) = \mathcal{W}(E_{[1\ 3\ 5]})$.

\begin{figure}[htbp]
    \centering    \begin{subfigure}[b]{0.45\textwidth}
        \centering
        \includegraphics[width=\textwidth]{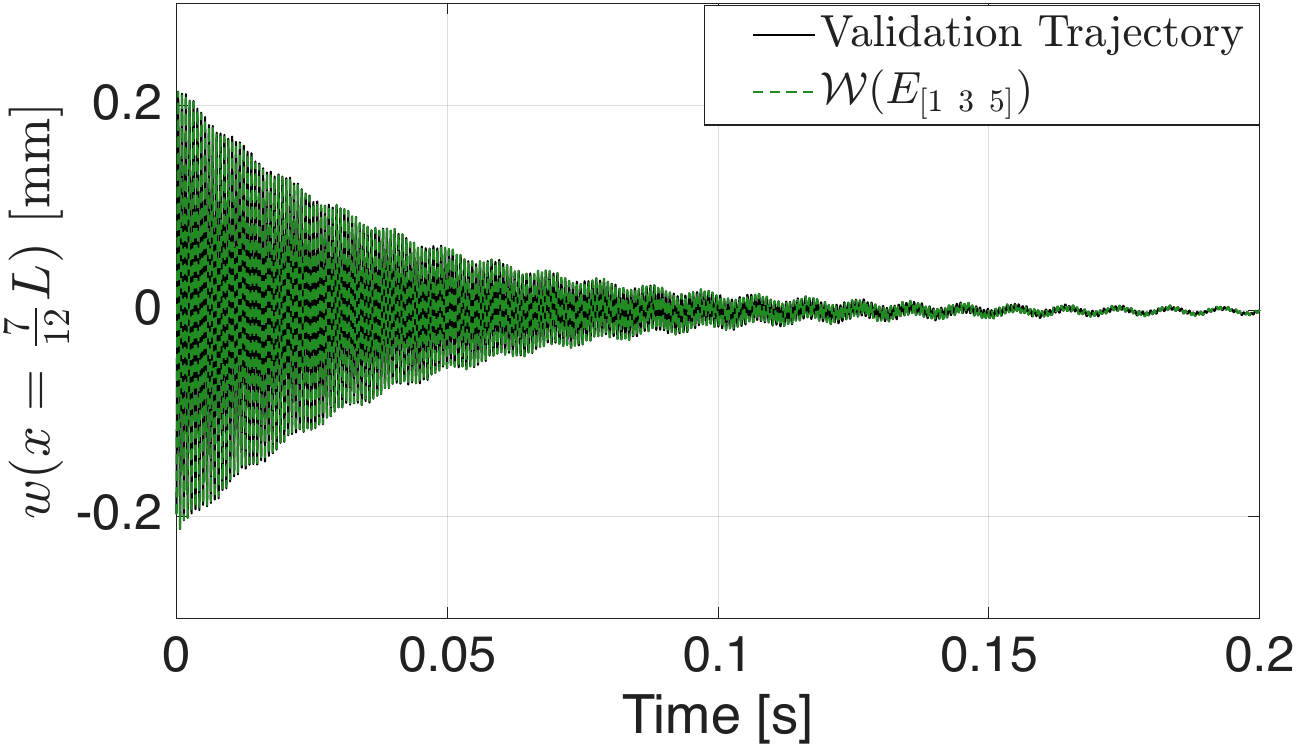}
        \caption{}
        \label{fig:VKBeam5thMode_Validation}
    \end{subfigure}
    \hfill
    \begin{subfigure}[b]{0.50\textwidth}
        \centering
        \includegraphics[width=\textwidth]{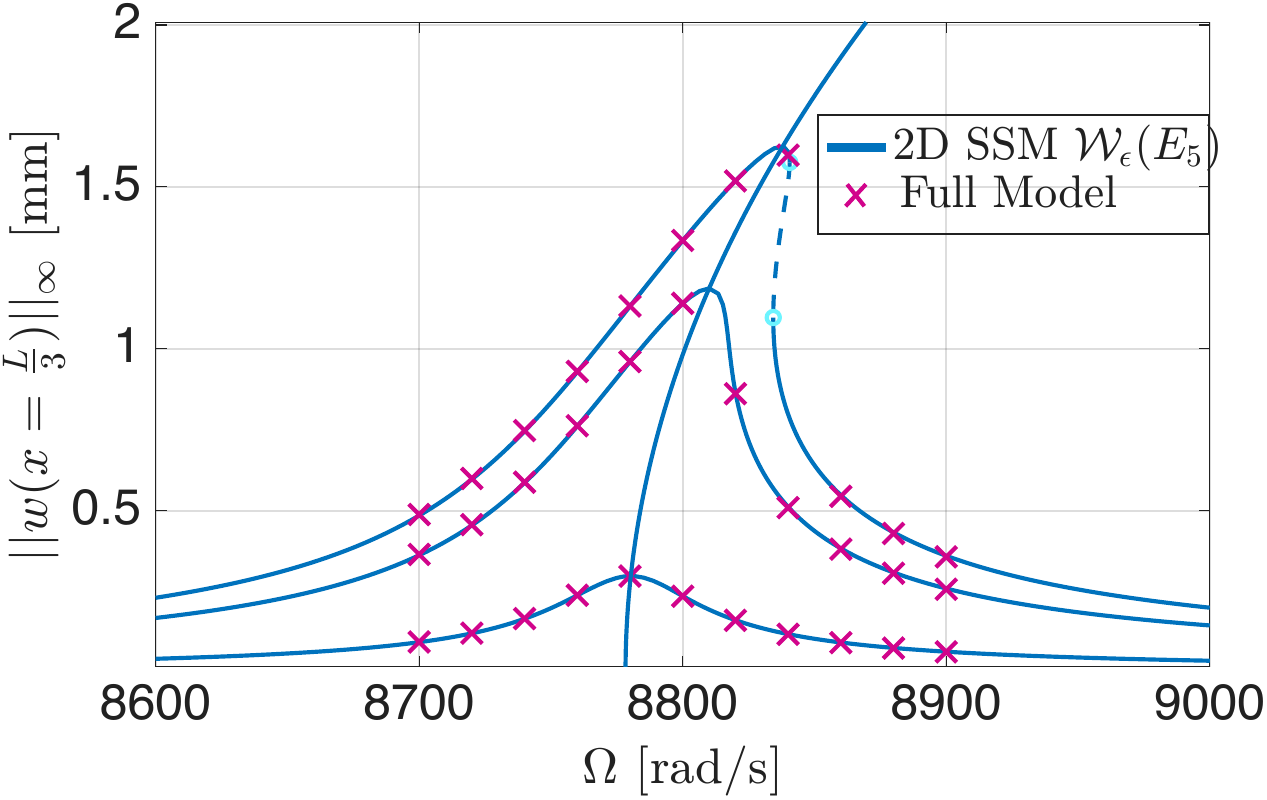}
        \caption{}
        \label{fig:FRFs5thVKBeam}
    \end{subfigure}
    \caption{The figures demonstrate the predictive power of the SSMs extracted for the von Kármán beam from data. Plot (a) shows the prediction of the test trajectory with an NMTE error of $0.05\%$, hence validating our SSM $\mathcal{W}(E_{[1\ 3\ 5]})$ model. Plot (b) demonstrates the accuracy of the blind frequency response predictions using the 2D SSM $\mathcal{W}_{\epsilon}(E_{5})$. The forcing amplitudes are $\epsilon =\{100, 400, 550\}$ [N].  The cyan circles indicate saddle-node bifurcations where the periodic orbit changes its stability type.}

\end{figure}

We project the training data onto the tangent space  $T_{\vec{0}}\mathcal{W}(E_{\vec{m}}) = E_{1} \oplus E_{3} \oplus E_{5}$ using using the dual basis $\mat{W}$ constructed from the corresponding left eigenvectors. The spectrogram in Fig. \ref{fig:VKBeam5thMode_Spectrogra} shows
a strong activation of the fifth bending mode, and a relatively weaker presence of modes 1 and 3 with $e(\omega)<15$ [dB]. We use constrained regression to learn a cubic model for the reduced dynamics, while restricting the dependence on the the slower normal coordinates to a linear dependence. The reduced dynamics in modal coordinates are 
\begin{align}
\dot{\vec{p}} 
    =&
     \begin{pmatrix}    
 -2.0 + 657.7i & 0 & 0 & 0 & 0 & 0\\
0 &   -2.0 - 657.7i & 0 & 0 & 0 & 0 \\
0 & 0 & -5.8 + 3554i & 0 & 0 & 0 \\
0 & 0 & 0 & -5.8 - 3554i & 0 & 0 \\
0 & 0 & 0 & 0 & -26.3 + 8778i & 0 \\
0 & 0 & 0 & 0 & 0 & -26.3 - 8778i 
\end{pmatrix}  
\begin{pmatrix}
        p_{1} \\ p_{2} \\ p_{3} \\ p_{4} \\ p_{5} \\ p_{6}
    \end{pmatrix}  \\ 
    & + \sum_{\substack{ 2\leq |\vec{\alpha}| \leq 3 \\  \alpha_{1}+\alpha_{2}+ \alpha_{3}+\alpha_{4} \leq 1}} \vec{c}_{\vec{\alpha}}\    p_{1}^{\alpha_{1}}\ p_{2}^{\alpha_{2}}\  p_{3}^{\alpha_{3}}\ p_{4}^{\alpha_{4}}\  p_{5}^{\alpha_{5}}\ p_{6}^{\alpha_{6}}. \nonumber   
    \label{eq:Ex2.1.1.ConstrainedRegression}
\end{align}
In subsection \ref{subsection:Appendix_ex5.2.1} of Appendix \ref{AppendixA2ConstrainedRegression}, we demonstrate that a cubic fit without constrained regression leads to overfitting. We use a linear model to parametrize the geometry $\mathcal{W}(E_{[1\ 3\ 5]})$. Figure \ref{fig:VKBeam5thMode_Validation} shows our prediction of the test trajectory, whose NMTE error is $0.05\%$. We plot the vertical displacement $w\left(x=\frac{7}{12}L\right)$ since this observable is significantly excited by all three modes (see the linear mode shapes in Fig. \ref{fig:VKBeam_ModeShapes}).

Next, we extract $\mathcal{W}(E_{5})$ as explained in Section \ref{section:ssmextraction}. We use SSMTool to compute its normal form dynamics,
\begin{align}
\frac{\dot{\rho}}{\rho}&= - 26.3 - 0.576\rho_{1}^{2} + \mathcal{O}(\rho_{1}^{4}), \\
\dot{\theta} &=
   8778.3 + 184.4\rho_{1}^{2} + \mathcal{O}(\rho_{1}^{4}) . 
\label{eq:VKBeam5thMode_primarySSMdynamics}
\end{align}
For forced response predictions, we compute $\vec{r}_{1}(\Omega t)$ \eqref{eq:perturbedgdimdynamics} by first projecting the forcing vector onto $E_{1} \oplus E_{3} \oplus E_{5}$ using the left eigenvectors and computing the leading-order corrections\eqref{eq:pertubedddimensionalgeometry} and \eqref{eq:pertubedddimensionaldynamics} to $\mathcal{W}_{\epsilon}(E_{5})$. We consider forcing amplitudes $\epsilon =\{100, 400, 550\}$ [N]. Figure \ref{fig:FRFs5thVKBeam} shows a close agreement between our FRC predictions using $\mathcal{W}(E_{5})$ and time integration of the full finite-element model.

\subsubsection{Higher quasi-periodic Forcing}
Now, we consider quasi-periodic forcing of the form $F\left(\vec{\Omega} t\right)=\epsilon \left( f_{1} \cos{\Omega_{1} t} + f_{2}\cos{\Omega_{2} t} \right)$, where $\Omega_{1} = \left[0.9\cdot \text{Im}\lambda_{1}\ 1.1\cdot\text{Im}\lambda_{1} \right]$ and  $\Omega_{2} = \left[0.9\cdot \text{Im}\lambda_{9}\ 1.1\cdot\text{Im}\lambda_{9} \right]$. The set of resonant eigenvalues is  $\mathcal{R}=\{\lambda_{1}, \lambda_{2},\lambda_{9},\lambda_{10} \}$. Therefore, we need to identify $\mathcal{W}(E_{\vec{l}}) = \mathcal{W}(E_{[1\ 5]})$ from data.

The training trajectory used in the last subsection had an initial condition that reveals the nonlinear dynamics of mode 5. Here, additionally, we need training data that also reveal the nonlinear dynamics of modes 1. Hence, we generate an additional training trajectory, whose initial condition is a linear combination of vectors that span $E_{1}$.

\begin{figure}[htbp]
    \centering    \begin{subfigure}[c]{0.45\textwidth}
        \centering
        \includegraphics[width=\textwidth]{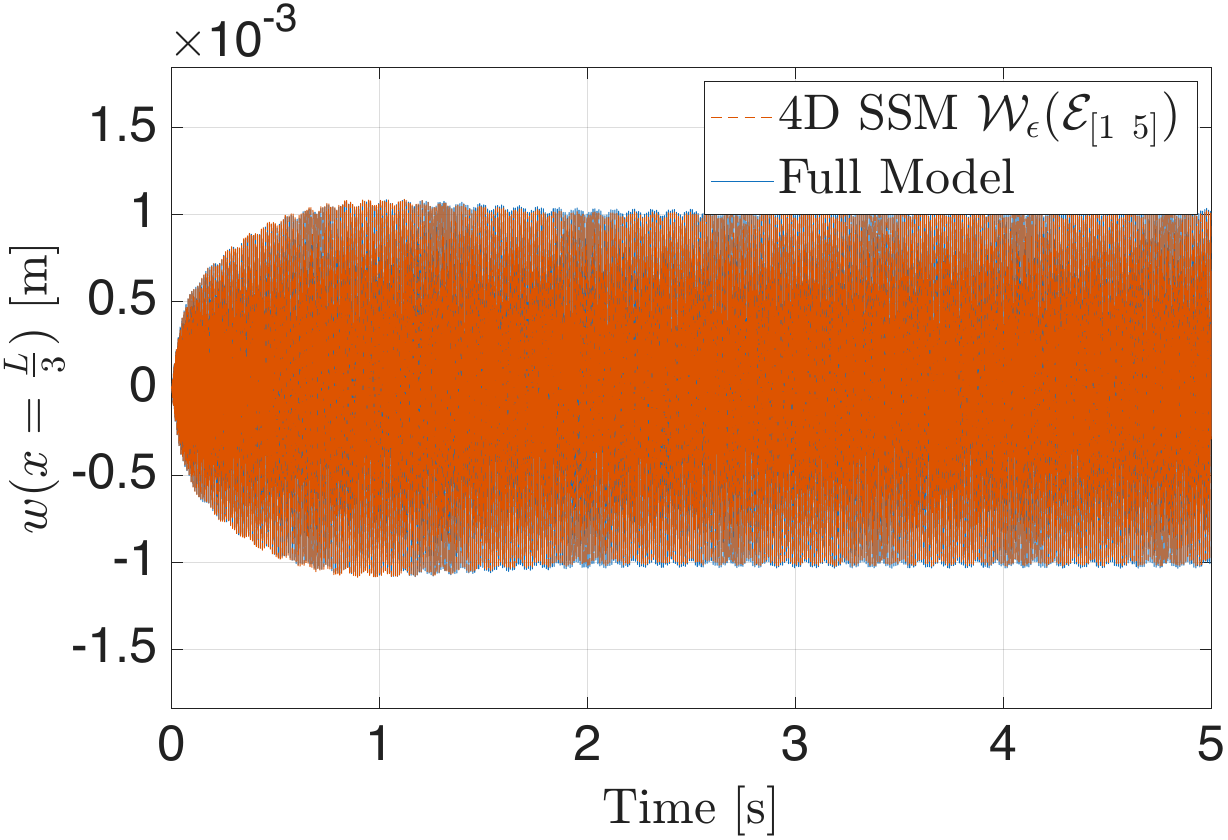}
        \caption{}
        \label{fig:ex2quasiperiodictimeseries}
    \end{subfigure}
    \hfill
    \begin{subfigure}[c]{0.45\textwidth}
        \centering
        \includegraphics[width=\textwidth]{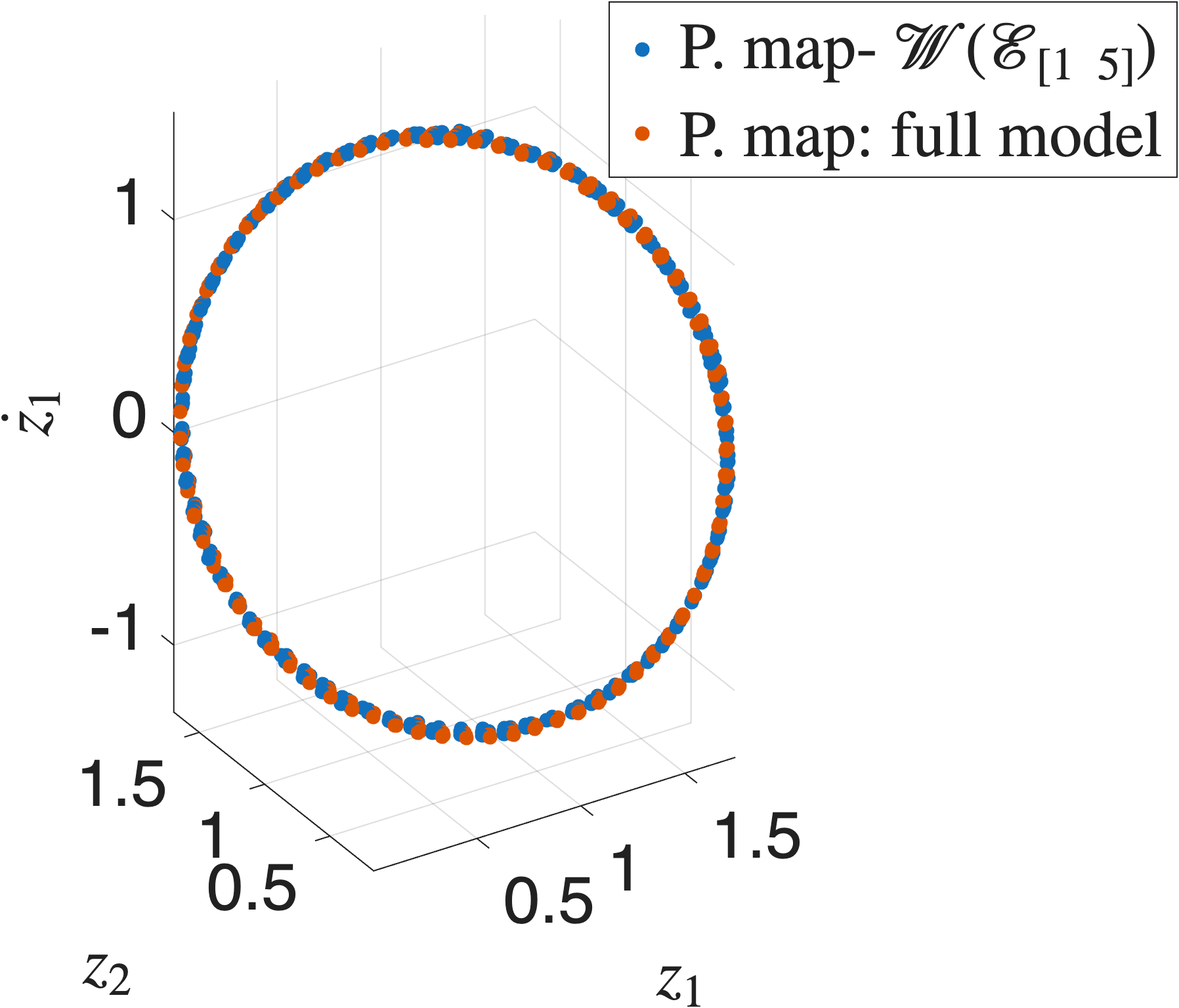}
        \caption{}
        \label{fig:ex2PoincareMap}
    \end{subfigure}
    \caption{The plots demonstrate the predictive power of the SSM $\mathcal{W}(E_{[1\ 5]})$ constructed for the von Kármán beam. Plot (a) shows the prediction of the forced trajectory under quasi-periodic forcing for forcing amplitudes $\epsilon f_{1} = 2$ [N], $\epsilon f_{2} = 150$ [N] and frequencies $\Omega_{1} = 657.7$ [rad/s] and $\Omega_{2} = 8778.3$ [rad/s]. The NMTE error is $3.73\%$. Plot (b) shows the accuracy of the Poincaré-map on the converged steady state. For clear visualization, the vertical displacements at $\frac{L}{3}$ and $\frac{L}{2}$, labeled as $z_{1}$ and $z_{2}$, and the velocity $\dot{z}_{1}$ are all normalized by dividing them with their respective standard deviations.}

\end{figure}

The spectrogram of this additional trajectory only shows a nonnegligible oscillation frequency of mode 1. Our choice of the larger-dimensional SSM, therefore, remains
$\mathcal{W}(E_{[1\ 3\ 5]}) \supset \mathcal{W}(E_{[1\ 5]})$, except that now we train it on a larger domain. We learn a cubic model for the reduced dynamics on $\mathcal{W}(E_{[1\ 3\ 5]})$ of the form

\begin{equation}
\dot{\vec{p}} 
    = \sum_{\substack{ 1\leq |\vec{\alpha}| \leq 3 \\ \alpha_{3}+\alpha_{4} = 1}} \vec{c}_{\vec{\alpha}}\    p_{1}^{\alpha_{1}}\ p_{2}^{\alpha_{2}}\  p_{3}^{\alpha_{3}}\ p_{4}^{\alpha_{4}}\  p_{5}^{\alpha_{5}}\ p_{6}^{\alpha_{6}}. 
    \label{eq:ex5.2.2.ConstrainedRegression}
\end{equation}
In Subsection \ref{subsection:Appendix_ex5.2.2} of Appendix \ref{AppendixA2ConstrainedRegression}, we demonstrate that a cubic fit without constrained regression leads to overfitting. After learning a cubic model for the geometry $\mathcal{W}(E_{[1\ 3\ 5]})$, we extract its 4D submanifold $\mathcal{W}(E_{[1\ 5]})$ of interest. The 4D normal form reduced dynamics on $\mathcal{W}(E_{[1\ 5]})$ are
\begin{align}
    \dot{\rho}_1 &= - 1.97\rho_1 - 0.002\rho_1^3 + 5.4\rho_1 \rho_2^2  + \mathcal{O}(|\vec{\rho}|^{4}) \\
\dot{\theta}_{1} &= 658 + 35.2\rho_1^2 + 86.1\rho_2^2 + \mathcal{O}(|\vec{\rho}|^{4}) \\
\dot{\rho}_2 &= - 26.3\rho_2 - 6\rho_1^2 \rho_2 - 0.71\rho_2^3  + \mathcal{O}(|\vec{\rho}|^{4}) \\
\dot{\theta}_{2} &=  8778  + 9.64\rho_1^2 + 184\rho_2^2 + \mathcal{O}(|\vec{\rho}|^{4}) 
\end{align}
To predict the response under quasi-periodic forcing, we project the forcing vector $\vec{r}_{1} $ using the corresponding matrix $\mat{W}$ of left eigenvectors. We compute leading-order quasi-periodic corrections \eqref{eq:pertubedddimensionalgeometry} and \eqref{eq:pertubedddimensionaldynamics} to the 4D $\mathcal{W}_{\epsilon}(E_{[1\ 5]})$ . We apply the two-frequency forcing with amplitudes $\epsilon f_{1} = 2$ [N] and $\epsilon f_{2} = 150$ [N] at frequencies $\Omega_{1} = 657.7$ [rad/s] and $\Omega_{2} = 8778.3$ [rad/s], respectively. These frequencies coincide with the linear natural frequencies of modes 1 and 5 and thus produce a resonant response in both modes. The amplitudes are chosen to drive the response into the nonlinear regime covered by the training data. Figure \ref{fig:ex2quasiperiodictimeseries} shows an excellent trajectory prediction, with NMTE error = $3.73   \%$. Focusing on the quasi-periodic steady state, we plot a Poincaré map in Fig. \ref{fig:ex2PoincareMap}, demonstrating the close agreement with simulations of the full model. 

\subsection{Example 3: SSMs in high-frequency nonlinear experimental tank sloshing}
\begin{figure}[htbp]
    \centering
    \begin{subfigure}[c]{0.45\textwidth}
        \centering
        \includegraphics[width=1.1\textwidth]{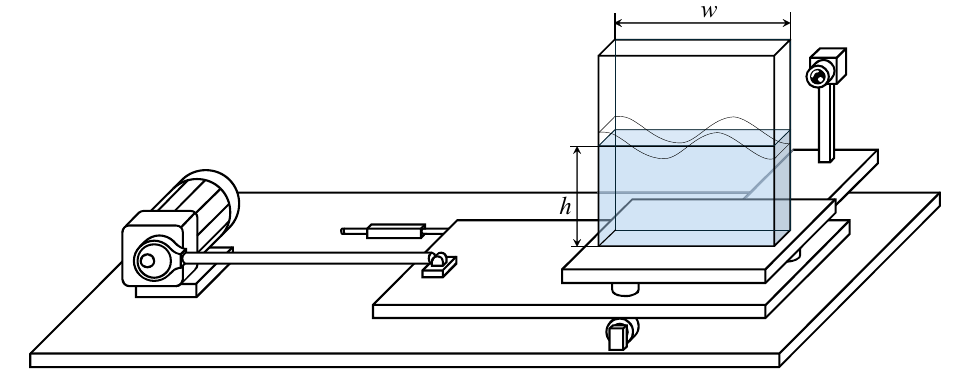}
        \caption{}
        \label{fig:tank_sloshing}
    \end{subfigure}
    \hfill
       \begin{subfigure}[c]{0.4\textwidth}
        \centering
        \includegraphics[width=\textwidth]{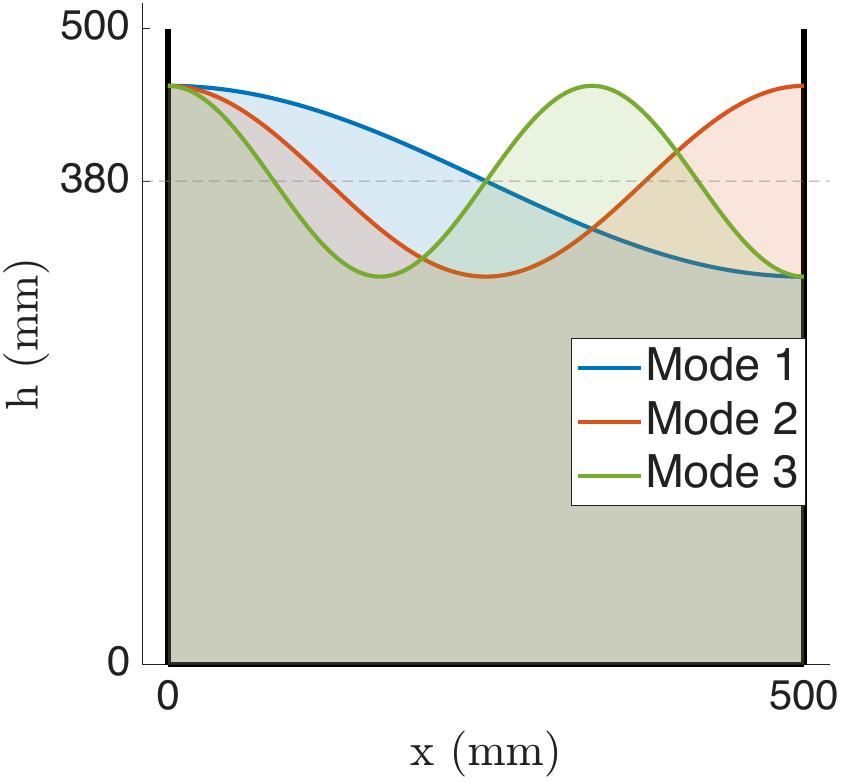}
        \caption{}
        \label{fig:Ex3_Tankmodes}
    \end{subfigure}
 
    \caption{Plot (a) shows a sketch of the sloshing experiment setup. The external forcing resonates with the third sloshing mode. Plot (b) shows the first 3 linear sloshing modes.}

\end{figure}

In our final example, we model and predict experimental nonlinear tank sloshing. Figure \ref{fig:tank_sloshing} shows a rectangular tank of width $w$= 500 mm and depth = 50 mm. The tank is partially filled with water up to a height $h=380$  mm. A motor forces the platform underneath the tank to displace horizontally. More details regarding the setup can be found in \cite{Bauerlein2021PhaseLag}. Linear modal analysis of the system can be performed using potential theory \cite{Faltinsen2009Sloshing}. The $k$-th eigenfrequency of the linearized system is

\begin{equation}
    \omega_k = \sqrt{\frac{g\pi}{w}k\tanh\left(\pi k \frac{h}{w}\right)},
\end{equation}
and the mode shapes are given by
\begin{equation}
    {u}_k = \cos\left(\frac{k\pi x}{ w}\right), \quad x \in [0, w].
\end{equation}
Figure \ref{fig:Ex3_Tankmodes} shows the linear modeshapes of the first 3 modes, whose linear eigenfrequcies are $[7.785,11.1,13.6]$ rad/s. Only anti-symmetrical (odd) modes can be linearly excited by the available horizontal surge excitation. In \cite{Bauerlein2021PhaseLag,Cenedese2022a,Axas2022}, the excitation frequency resonates with the slowest mode of the system, i.e., $\mathcal{R}=\{ \lambda_{1},\lambda_{2}\}$. Here, instead, we increase the excitation frequency such that it resonates with the third mode of the system. Therefore, we have $\mathcal{R}=\{ \lambda_{5},\lambda_{6}\}$, $E_{l} = E_{3}$, and our objective is to learn the nonslow 2D SSM $\mathcal{W}(E_{3})$.

To generate free decay data, we first force the system with an excitation amplitude and frequency close to 1.99 [mm] and $13.6$ [rad/s], respectively, then turn off the motor and start recording the free decay of the water surface. We use five trajectories for training, which suffice to learn an accurate SSM-reduced model, and two trajectories for testing. We apply a Savitzky–Golay filter \cite{savitzky1964smoothing,SignalProcessingToolbox} to smoothen the displacement measurements.  The measurements consist of 954 evenly distributed surface points with intervals of $\Delta s \approx 0.525$ [mm]. The time sampling is $\Delta t= 0.01$ [s]. 

\begin{figure}[htbp]
    \centering
    \begin{subfigure}[b]{0.47\textwidth}
        \centering
        \includegraphics[width=\textwidth]{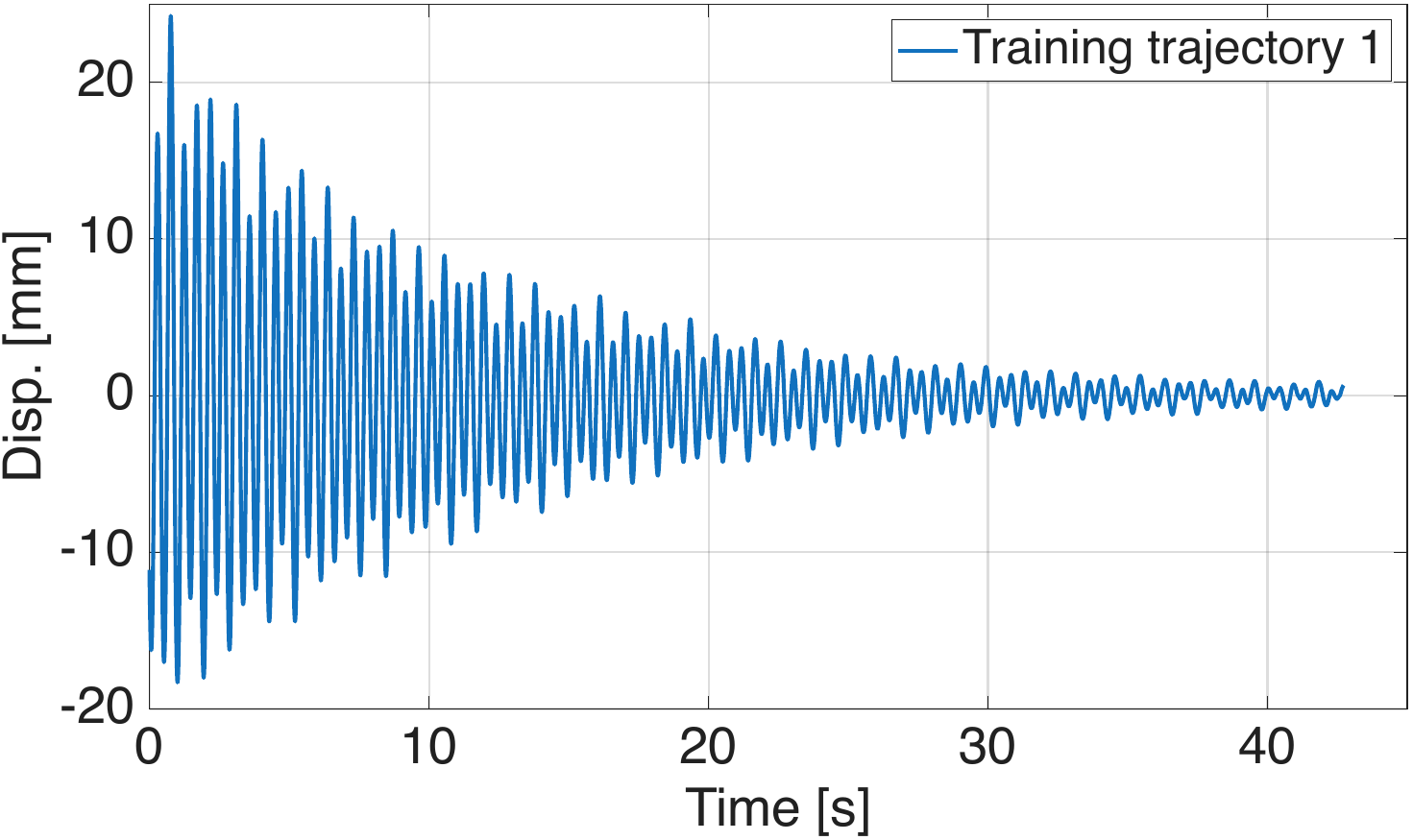}
        \caption{}
        \label{fig:Ex3_FreeDecay}
    \end{subfigure}
    \hfill
       \begin{subfigure}[b]{0.47\textwidth}
        \centering
        \includegraphics[width=\textwidth]{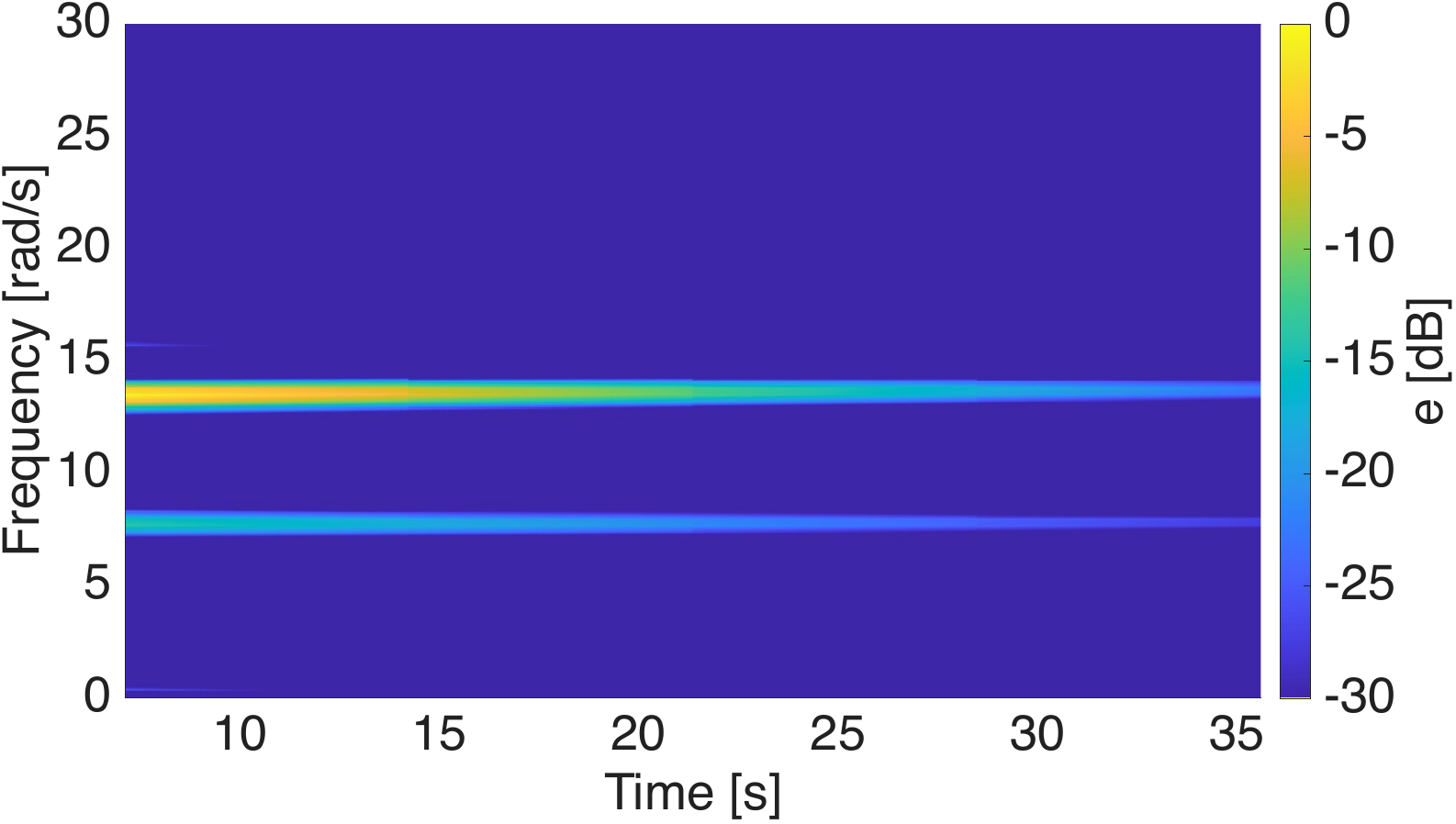}
        \caption{}
        \label{fig:Ex3_Spectrogram}
    \end{subfigure}
 
    \caption{Time and frequency domain representations of a training trajectory in the third sloshing problem. The observable is the vertical displacement of the water surface at  $x\approx 167$ [mm]. Plot (a) shows the free decay time response. Plot (b) shows its spectrogram.}

\end{figure}

To visualize the results, we select the vertical displacement response at  $x\approx167$ [mm], which is an antinode for mode 3. Figure \ref{fig:Ex3_FreeDecay} shows the free decay measurements for one training trajectory, while Fig. \ref{fig:Ex3_Spectrogram} shows its spectrogram. As expected, there is a dominant participation of the third oscillation frequency. Moreover, the spectrogram indicates a relatively weaker presence of the oscillation frequency of mode 1. The same observations holds for all five training trajectories. Therefore, we have $\mathcal{L} = \{\lambda_{1},\lambda_{2},\lambda_{5},\lambda_{6}\}$ and the SSM $\mathcal{W}(E_{\vec{m}}) =  \mathcal{W}(E_{[1\ 3]}) \supset \mathcal{W}(E_{3})$ is four-dimensional. 

\begin{figure}[htbp]
    \centering
    \begin{subfigure}[b]{0.45\textwidth}
        \centering
        \includegraphics[width=\textwidth]{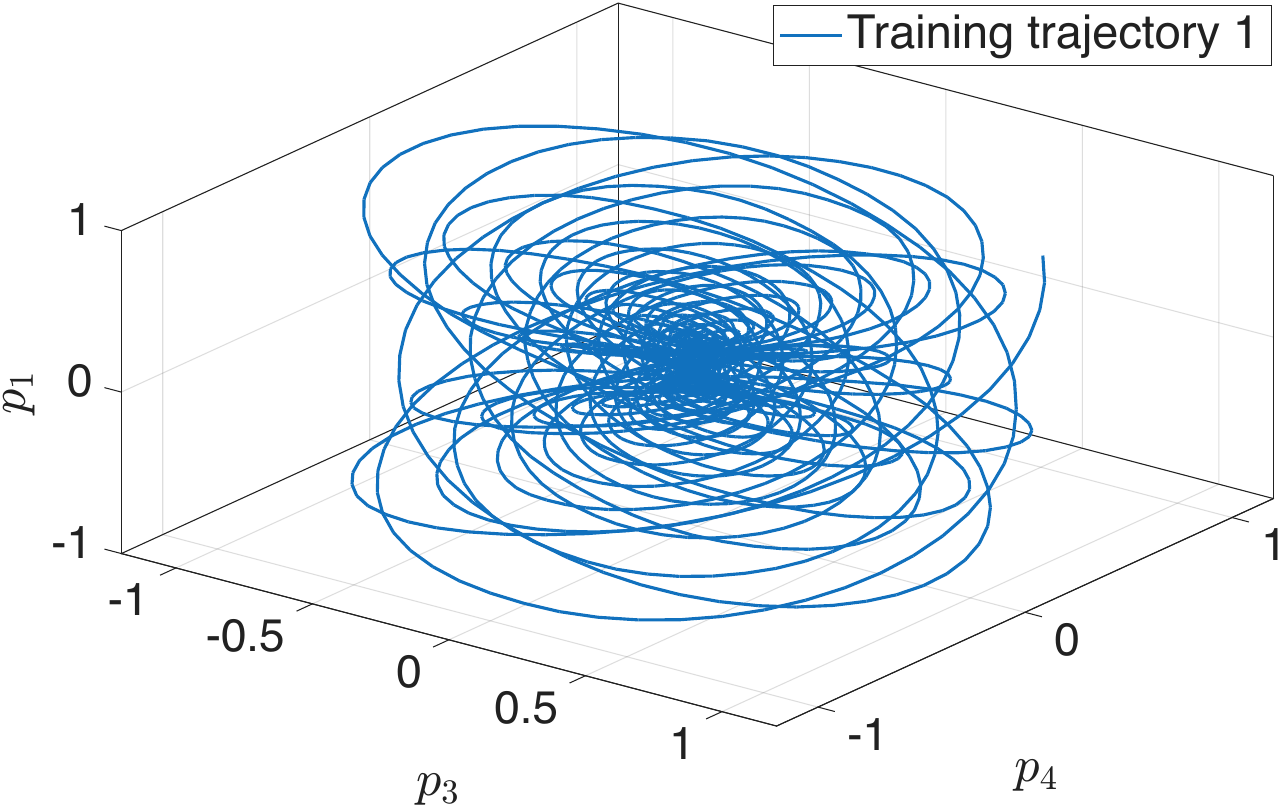}
        \caption{}
        \label{fig:Ex3_ProjFastCoords}
    \end{subfigure}
    \hfill
       \begin{subfigure}[b]{0.45\textwidth}
        \centering
        \includegraphics[width=\textwidth]{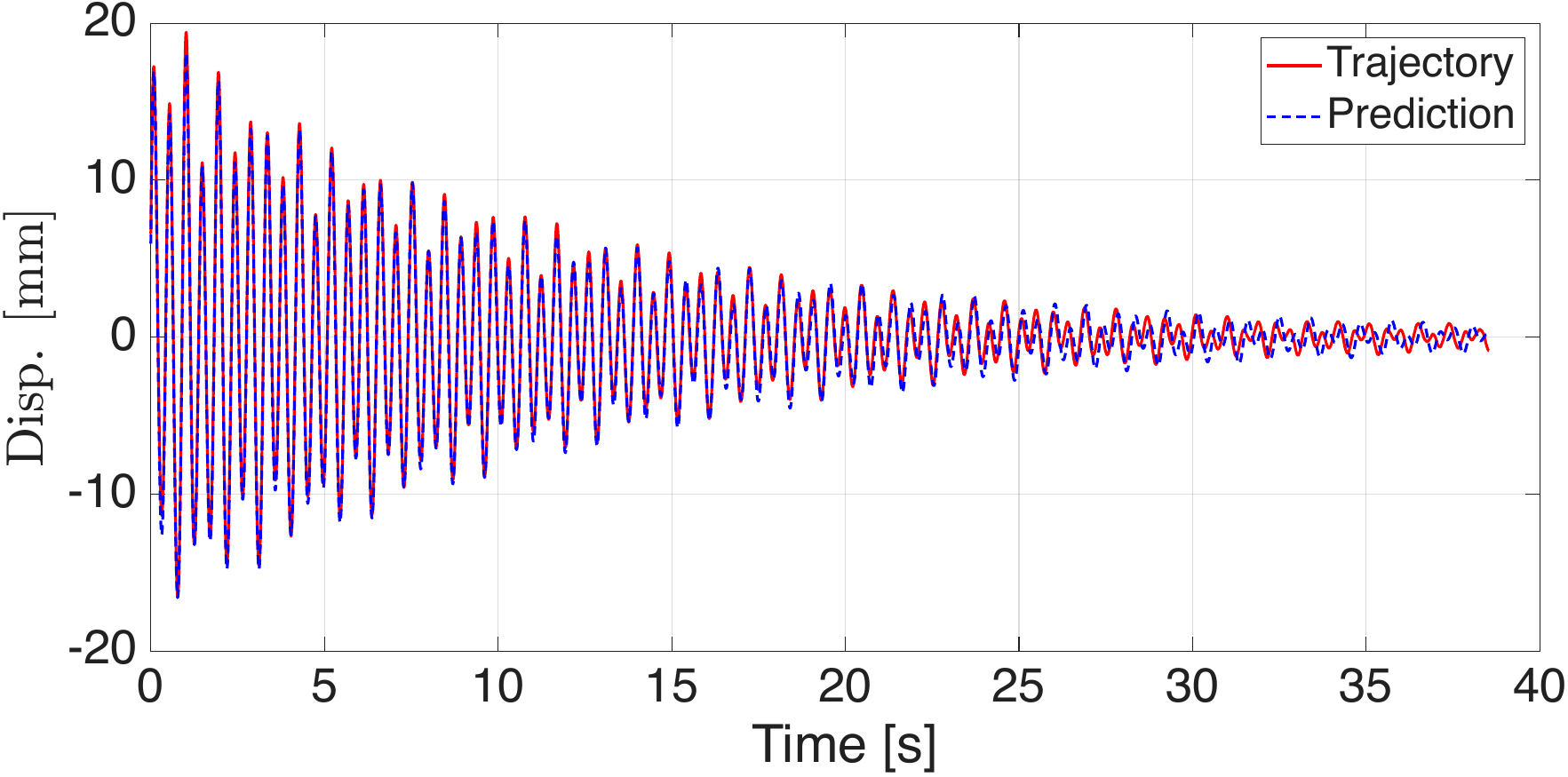}
        \caption{}
        \label{fig:ex3_testtrajectory}
    \end{subfigure}
 
    \caption{Free decay trajectories in the sloshing problem. Plot (a) shows the projection of a training trajectory onto three reduced coordinates. Plot (b) shows the prediction of a validation trajectory using the SSM model $\mathcal{W}(E_{[1\ 3]})$. The $y$-axis features the vertical displacement at the water surface at $x\approx 167$ [mm]. The mean NMTE error on both validation trajectories is $4.1\%$.}

\end{figure}

Using Whitney's embedding theorem \cite{whitney1944self}, we seek an embedding of $\mathcal{W}(E_{[1\ 3]})$ in the observable space. Since the data consists only of displacements, we numerically compute the velocities using a finite-difference scheme. The velocities are appended to the observed displacements, and hence the final dimension of the observable space is $\vec{z} \in \mathbb{R}^{1,908}$. We approximate the tangent space at the origin using the conservative mode shapes

\begin{equation}   T_{\vec{0}}\mathcal{W}(E_{\vec{m}})\approx \text{range}\left(\mat{V} \right) = \text{range} \left( \begin{bmatrix}
        \cos \left( \frac{0\cdot\Delta s\cdot \pi}{w}\right) && 0 && \cos \left( \frac{0\cdot\Delta s\cdot 3\pi}{w}\right) && 0 \\
        \cos \left( \frac{1\cdot\Delta s\cdot \pi}{w}\right) && 0 && \cos \left( \frac{1\cdot\Delta s\cdot 3\pi}{w}\right) && 0 \\
        \vdots && \vec{0} && \vdots && \vec{0} \\
        \cos \left( \frac{953\cdot\Delta s\cdot \pi}{w}\right) && 0 && \cos \left( \frac{953\cdot\Delta s \cdot 3\pi}{w}\right) && 0 \\
        0 && \cos \left( \frac{0\cdot\Delta s\cdot \pi}{w}\right) && 0 && \cos \left( \frac{0\cdot\Delta s\cdot 3\pi}{w}\right) \\
        \vec{0} && \vdots && \vec{0} && \vdots \\
        0 && \cos \left( \frac{953\cdot\Delta s\cdot \pi}{w}\right) && 0 && \cos \left( \frac{953\cdot\Delta s\cdot 3 \cdot \pi}{w}\right)      
    \end{bmatrix}.
    \right)
     \in \mathbb{R}^{1,908\cross 4}
     \label{eq:Ex3_tangentspace}
\end{equation}
The projection of the training data onto the tangent space uses $\vec{p} = \mat{V}^{\dagger}\vec{x}$ where $\vec{p}\in\mathbb{R}^{4}$. Figure \ref{fig:Ex3_ProjFastCoords} shows the projection of a trajectory onto the fast reduced coordinates. The spectogram in Fig. \ref{fig:Ex3_Spectrogram} shows a weak participation of the slow normal coordinates. Hence, we use constrained regression to fit a cubic model for the reduced dynamics where the dependence on the slow variables is up to linear. The reduced dynamics in modal coordinates are
\begin{align} \dot{\vec{p}} =&  \begin{pmatrix} -0.0533 + 7.798\mathrm{i} && 0 && 0 && 0  \\ 0 && -0.0533 - 7.798\mathrm{i} && 0 && 0 \\ 0 && 0 && -0.0909 +13.606\mathrm{i} && 0 \\  0 && 0 && 0 && -0.0909 -13.606\mathrm{i}
\end{pmatrix} \begin{pmatrix}
{p}_{1} \\ {p}_{2} \\          {p}_{3} \\  p_{4}  \end{pmatrix} \nonumber \\ &+ \sum_{\substack{ 2 \leq|\vec{\alpha}|\leq 3\\
 \alpha_{1} + \alpha_{2} \leq 1 }} \vec{c}_{\vec{\alpha}}p_{1}^{\alpha_{1}}p_{2}^{\alpha_{2}}p_{3}^{\alpha_{1}}p_{4}^{\alpha_{2}},   \qquad \vec{\alpha} \in \mathbb{N}^{4},
\label{eq:sloshing_4D_dynamics}
\end{align}

We parametrize the geometry of $\mathcal{W}(E_{[1\ 3]})$ using a cubic model. For validation, we use $\mathcal{W}(E_{\vec{m}})$ to predict the free decay response of two unseen test trajectories. Figure \ref{fig:ex3_testtrajectory} shows close agreements with measurement data, with an average NMTE error = $4.1\%$, thus validating our model.

\begin{figure}[htbp]
    \centering
    \begin{subfigure}[b]{0.45\textwidth}
        \centering
        \includegraphics[width=\textwidth]{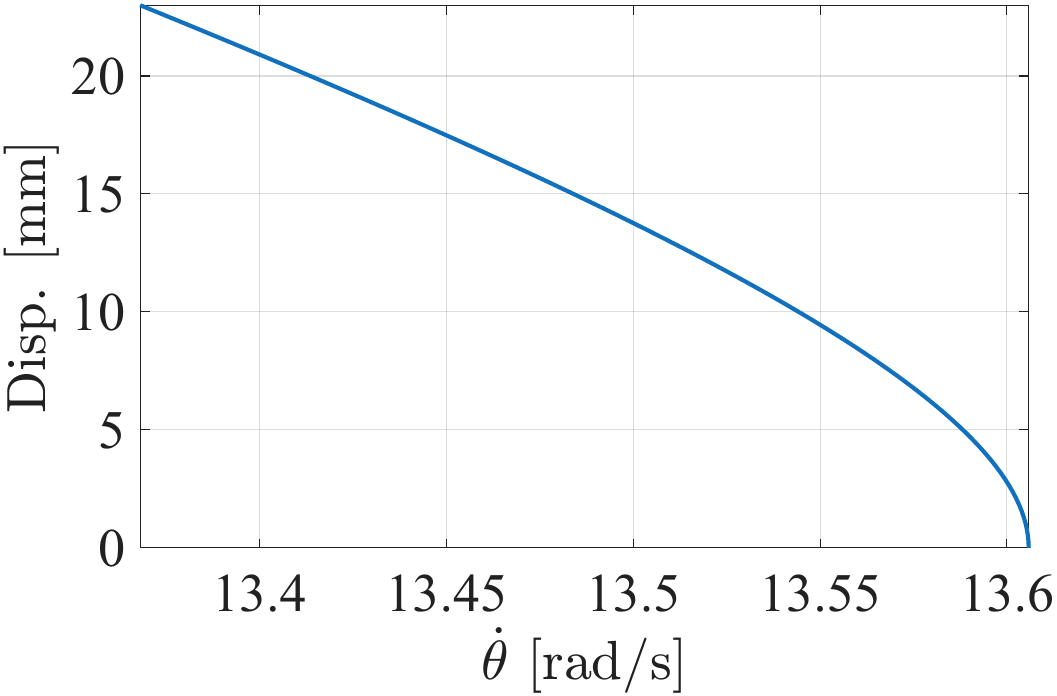}
        \caption{}
        \label{fig:Ex3_BB}
    \end{subfigure}
    \hfill
       \begin{subfigure}[b]{0.45\textwidth}
        \centering
        \includegraphics[width=\textwidth]{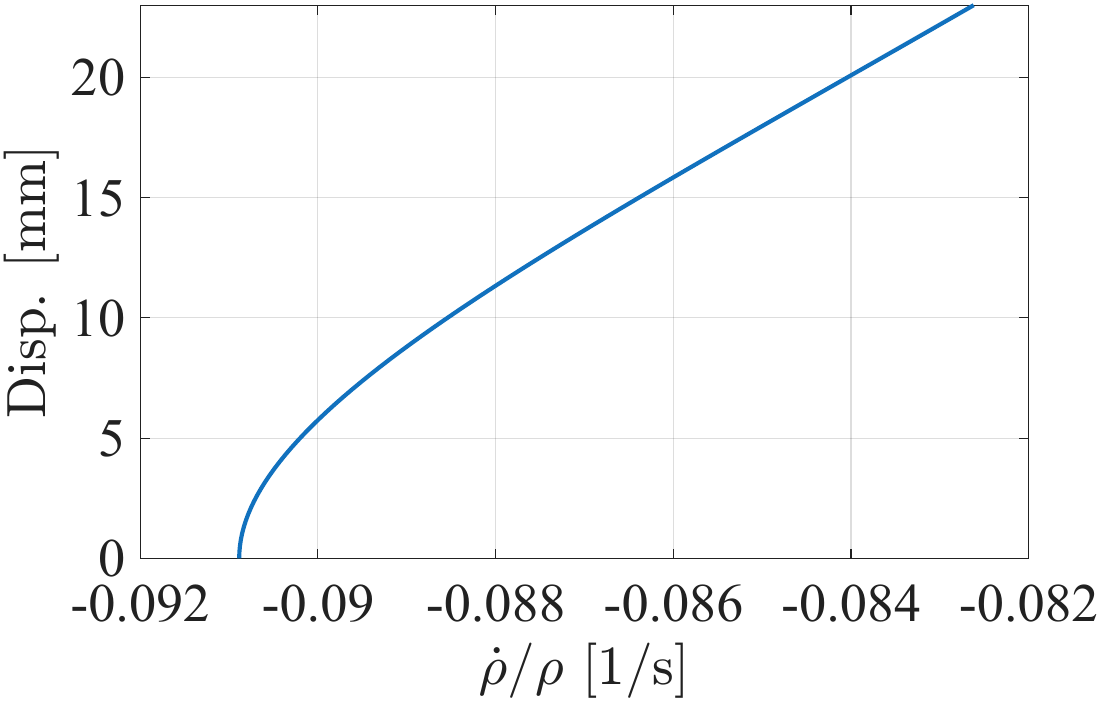}
        \caption{}
        \label{fig:Ex3_Damping}
    \end{subfigure}
 
    \caption{Plot (a) shows the nonlinear backbone curve of the third sloshing mode, while plot (b) shows its nonlinear damping. These are given by the normal form dynamics on $\mathcal{W}(E_{3})$, which are learned from data and expressed in \eqref{eq:NFsloshingFrequency} and \eqref{eq:NFsloshingDamping}. The $y$-axis features the vertical displacement at the water surface at $x\approx 167$ [mm].}

\end{figure}

Next, we compute the nonlinear dynamics of mode 3 by extracting $\mathcal{W}(E_{3}) \subset \mathcal{W}(E_{[1\ 3]})$ as explained in Section \ref{section:ssmextraction}. The normal form reduced dynamics on $\mathcal{W}(E_{3})$ are

\begin{align}
   \dot{\theta} &= 13.606 - 0.5111\rho_{1}^{2} - 0.0176\rho_{1}^{4} + \mathcal{O}(\rho^{6}),  \label{eq:NFsloshingFrequency}\\
   \frac{\dot{\rho}}{\rho} &= - 0.0909 + 0.0201\rho_{1}^{2}  - 0.0044\rho_{1}^{4} + \mathcal{O}(\rho^{6}), \label{eq:NFsloshingDamping}    
\end{align}
 which we use to plot the backbone and damping curves. Figure \ref{fig:Ex3_BB} shows that the third mode exhibits a softening behavior. Figure \ref{fig:Ex3_Damping} shows that its nonlinear damping rate decreases as the oscillation amplitude increases.

\begin{figure}[htbp]
    \centering
    \begin{subfigure}[b]{0.45\textwidth}
        \centering
        \includegraphics[width=\textwidth]{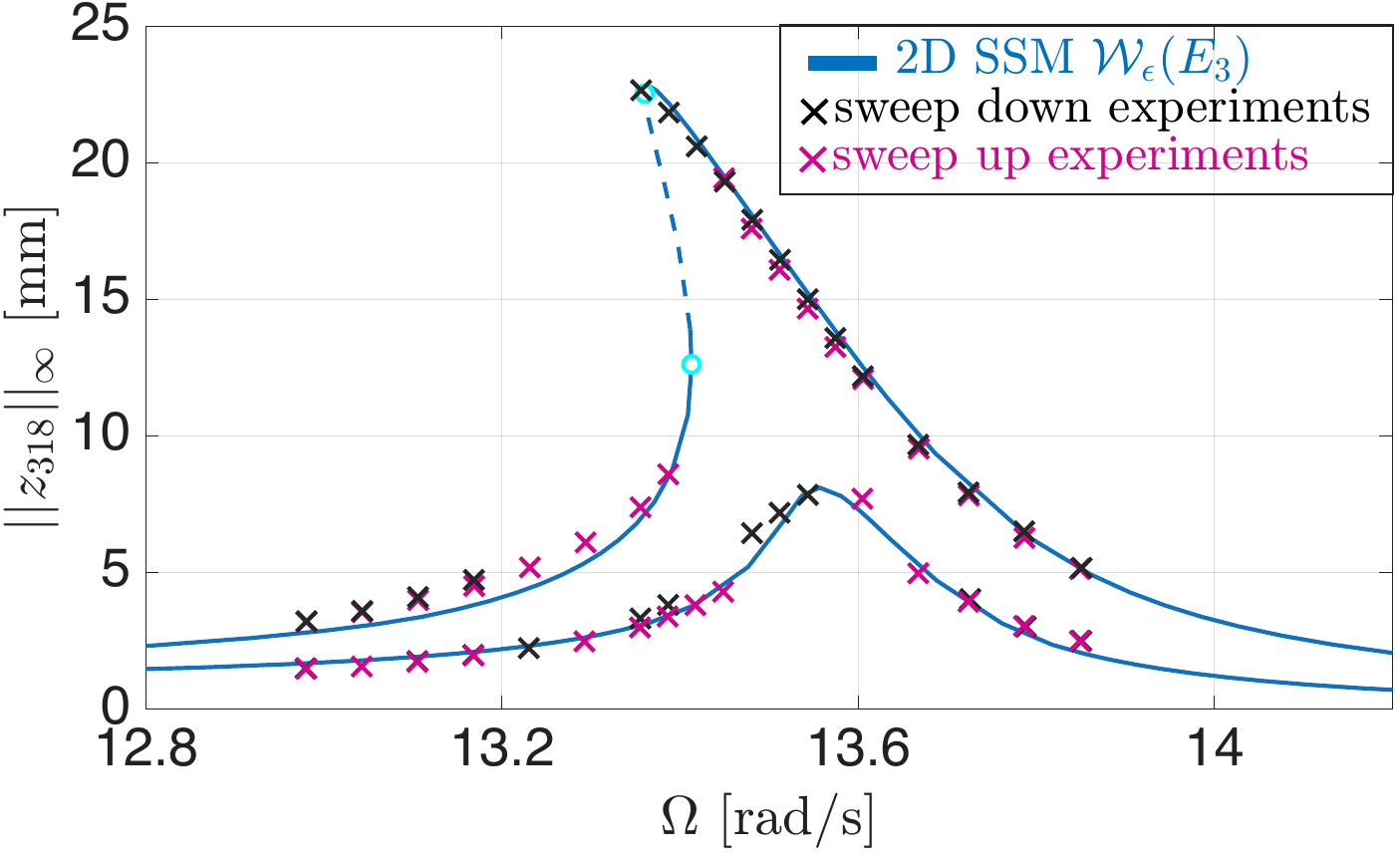}
        \caption{}
        \label{fig:Ex3_FRFs}
    \end{subfigure}
    \hfill
       \begin{subfigure}[b]{0.45\textwidth}
        \centering
        \includegraphics[width=\textwidth]{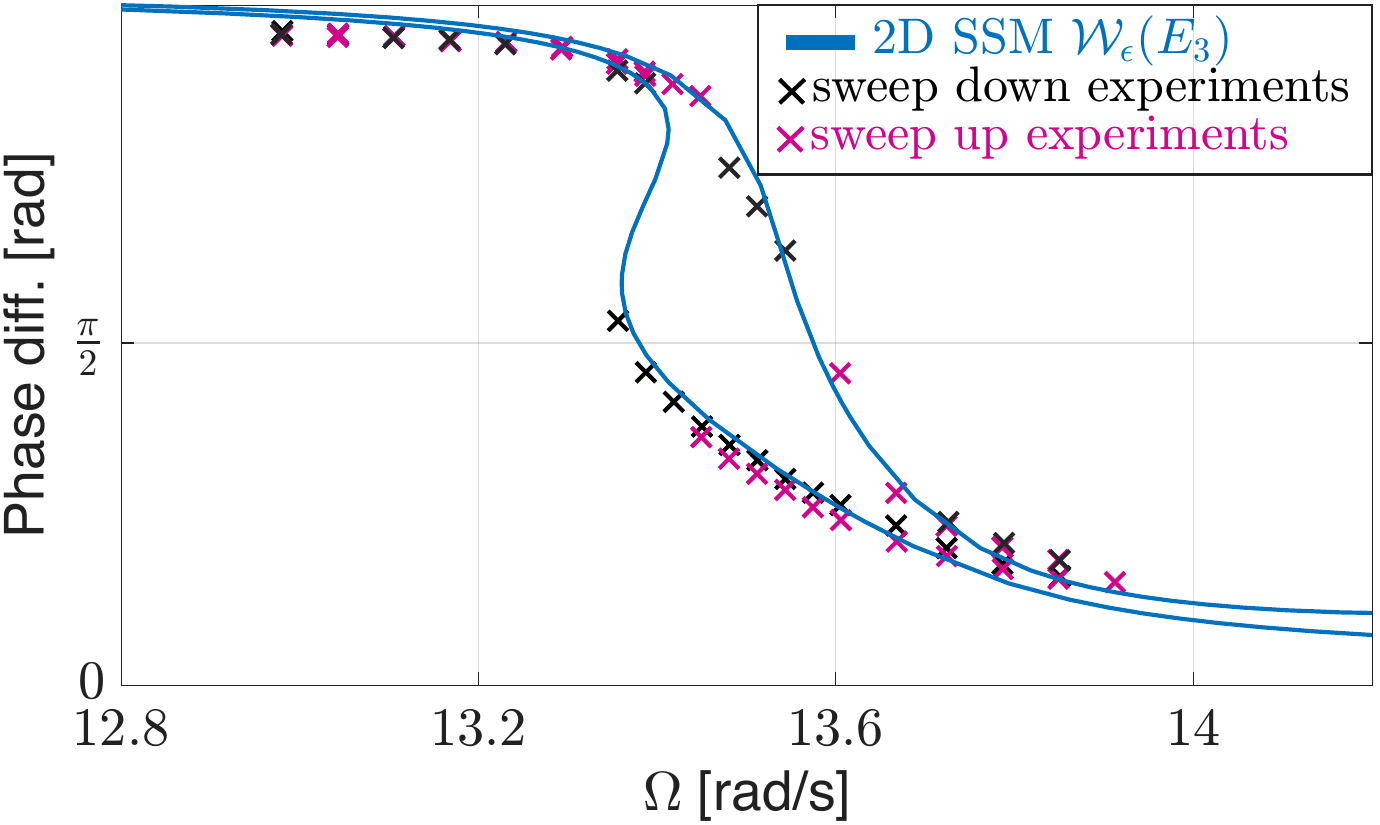}
        \caption{}
        \label{fig:ex3_phases}
    \end{subfigure}
 
    \caption{Forced response predictions for the sloshing problem using the 2D SSM $\mathcal{W}_{\epsilon}(E_{3})$. Plot (a) shows the FRCs predictions against experimental frequency sweeps. The $y$-axis features the vertical displacement at the water surface at $x\approx 167$ [mm]. Plot (b) shows the predictions of the phase shift between the forcing and the water displacement.  Cyan circles indicate saddle-node bifurcations where the periodic orbit changes its stability type. The nonautonomous perturbation to the reduced dynamics of $\mathcal{W}(E_{[1\ 3]})$ is given by Expression \eqref{eq:ex3_timedependentcorrection4DSSM}, where $\gamma = \{0.243,0.535\}$ [mm].}

\end{figure}

Next, we aim to predict the nonlinear sloshing response under periodic forcing resonating with mode 3. For small sloshing amplitudes, the projection of the forcing vector $\vec{f}_{1}$ onto the sloshing mode $j$ is given by \cite{Faltinsen2009Sloshing}

\begin{equation}
    f_{j} = \frac{2}{j\pi} \tanh{\left(\frac{\pi j}{w} h\right)}\left(\left(-1\right)^{j} -1 \right).
    \label{eq:ex3_sloshingForcingComps}
\end{equation}
Equation \eqref{eq:ex3_sloshingForcingComps} shows that the imposed horizontal surge excitation results in a forcing vector $\vec{f}_{1}$ with nonzero components only along the odd modes. Moreover, as the odd mode number increases, the forcing component along it decreases. Hence, the forcing component along mode 1 is larger than that along mode 3. Therefore, the geometry of $\mathcal{W}_{\epsilon}(E_{3})$ will have a nonnegligible time-dependent correction. Most importantly, we consider the correction due to the forcing component along mode 1. We compute the time-dependent correction to the reduced dynamics of $\mathcal{W}_{\epsilon}(E_{\vec{m}})$ as

\begin{equation}
    \epsilon \vec{r}_{1}(\Omega t) = \gamma \Omega^{2}  \begin{bmatrix}
        0 \\ f_{1} \\ 0 \\ f_{3}
    \end{bmatrix} \cos{\Omega t}.
    \label{eq:ex3_timedependentcorrection4DSSM}
\end{equation}
Expression \eqref{eq:ex3_timedependentcorrection4DSSM} is a projected base acceleration forcing vector. The scalar $\gamma \in \mathbb{R}$ is fixed for a given magnitude of imposed displacement and is calibrated using a single point in the FRC. We use SSMTool \cite{SSMTool} to compute the time-dependent corrections \eqref{eq:pertubedddimensionalgeometry} and \eqref{eq:pertubedddimensionaldynamics} to $\mathcal{W}_{\epsilon}(E_{3})$ and COCO \cite{Dankowicz2013} to perform the continuation of periodic orbits. Figures \ref{fig:Ex3_FRFs} and \ref{fig:ex3_phases} demonstrate the extrapolative power of our SSM-reduced model: even though the training data consist only of freely decaying trajectories, the model predicts forced responses that closely match the experimental FRCs and phase responses.

    \section{CONCLUSION}
    \label{section:conclusions}

    We have extended data-driven modeling of Spectral Submanifolds (SSMs) to model the nonlinear dynamics near higher modes. This fulfills two objectives. First, modal identification of nonlinear dynamical systems using SSMs has previously been limited to the slowest mode of the system. Here, we have successfully generalized this to higher nonlinear modes. Second, the extrapolative power of data-based SSMs under forcing has been also limited to resonances with the slowest mode of the system. This work generalizes this to periodic and quasi-periodic resonances with higher modes. 
    
    While it is true that trajectories with generic initial conditions in a neighborhood of the steady state are exponentially attracted to the slowest  SSM, we have shown that it is nevertheless possible to identify nonslow SSMs. Since SSMs form nested families, instead of directly learning nonattracting SSMs, we compute them as submanifolds of higher-dimensional ones. %The latter accurately model the training data. 
    
    Moreover, we have presented a constrained regression technique to optimize learning the reduced dynamics of high-dimensional SSMs. This enables learning accurate SSM models from a remarkably low number of trajectories, both from simulations and in experiments. We have shown using numerical examples that our constrained regression technique reduces the risk of overfitting.

    We have demonstrated our method on nonlinear beam vibrations and experimental tank sloshing. Specifically, we have successfully identified higher nonlinear modes in both examples using SSMs. Moreover, since SSMs persist under quasi-periodic forcing, we have used our models that are trained without forcing to extrapolate the resonant steady-state response emerging under periodic and quasi-periodic forcing.

\section{Data Availability}
The code and data supporting the findings of this study will be made publicly available in a GitHub repository.
\begin{appendices}
\section{Review of Computing PSDs}
\label{Sec:AppendixA1}
 Consider oscillatory systems, and let $x_{j}= x(t_{j})$ for $j=0,\dots,N-1$ be a displacement observable at equally spaced time samples of the nonlinear system \eqref{eq:dynamical_system}. We discuss the case of other observables later. The energy defined from a signal processing perspective is given by

\begin{equation}
    E=\sum_{j=0}^{N-1}|x_{j}|^{2}.
\end{equation}
By Parseval's theorem, this energy is equal to the sum of the spectral energies,

\begin{equation}  
    E=\sum_{j=0}^{N-1}|x_{j}|^{2}=\frac{{1}}{N}\sum_{k=0}^{N-1}|X(k)|^{2},  
\end{equation}
\noindent
with the Discrete Fourier Transform (DFT),
\begin{equation}
X(k) = \sum_{j=0}^{N-1} x_{j} \cdot e^{-i 2\pi \frac{k}{N} j}.
\label{eq:DFT}
\end{equation}
An observable $x(t_{j})$ of the autonomous dynamical system with $\epsilon=0$ will generally not be a steady-state signal. Therefore, we use a Short-Time-Fourier-Transform (STFT) to compute its spectrogram,

\begin{equation}
    X(m, k) = \sum_{j=0}^{M-1} x_{j + mH}\cdot \, w(j) \, e^{-i 2\pi k j / N_{\text{fft}}},
    \label{eq:STFT}
\end{equation}
where $w(j)$ is the Hamming window function, $M$ is the window length, $N_{\text{fft}}$ is the DFT length and $H = M-n_{\text{over}}$, where $n_{\text{over}}$ is the overlap length. Expression \eqref{eq:STFT} can be written as
\begin{equation}
    X(m, \omega_{k}) = \sum_{j=0}^{M-1} x_{j + mH}\cdot \, w(j) \, e^{-i \omega_{k}j/f_{s}} ,
    \label{eq:STFT2}
\end{equation}
where $\omega_{k}=2\pi k f_{s}/ N_{\text{fft}}$ and $f_{s}$ is the sampling rate. The one-sided Power Spectral Density (PSD) is then given by

\begin{equation}
    \texttt{psd}(m,\omega_{k}) = \frac{|\tilde{X}(m,\omega_{k})|^2}{f_{s} \cdot \sum_{j} w(j)^{2}},
    \label{eq:PSD}
\end{equation}
 where $\tilde{X}(m,\omega_{k}) = X(m,\omega_{k})$ if the observable $x(t_{j})$ is a displacement observable. For the one-sided PSD, all frequency bins except zero and the Nyquist frequency are doubled. We compute $\texttt{psd}(m,\omega_{k})$ using Matlab's Signal Processing Toolbox \cite{SignalProcessingToolbox}. Generally speaking, for systems with a stable fixed point, the PSD of the amplitude-dependent oscillation frequencies will decay monotonically unless internal resonances are present. Since the nonlinearities will be most active at the highest amplitude of oscillations, we focus on the initial window of the spectrogram $\texttt{psd}(0,\omega_{k})$. Specifically, we want to examine if the PSDs of different oscillation frequencies are separated by orders of magnitude. Therefore, we introduce the log-scale normalized PSD,
\begin{equation}
    e(\omega_{k}) = 10 \log_{10} \left(\frac{\texttt{psd}(0,\omega_{k})}{\texttt{psd}_{\text{ref}}}\right)\quad [dB],
    \label{eq:dB_appendix}
\end{equation}
where $\texttt{psd}_{\text{ref}} = \max_{\omega_{k}}\texttt{psd}(0,\omega_{k})$. For observables consisting of higher time derivatives of displacements, the STFT used in computing PSDs \eqref{eq:PSD} must be properly normalized with respect to frequencies. For example, for an observable velocity, we use $\tilde{X}(m,\omega_{k})=X(m,\omega_{k})/\left(i\omega_{k}\right)$ for $k>0$.

\section{Performance of Constrained Regression} \label{AppendixA2ConstrainedRegression}
Here, we show the importance of using constrained regression by considering the reduced dynamics identified in Example 2.

\subsection{Example 5.1.1: Regression of Reduced Dynamics}
\label{subsection:Appendix_ex5.2.1}
Instead of the reduced dynamics model \eqref{eq:Ex2.1.1.ConstrainedRegression}, obtained by constrained regression, we perform a direct regression for a cubic polynomial. The resulting model is

\begin{align}
\dot{\vec{p}} 
    =&
     \begin{pmatrix}    
 -0.6 + 3527.3i & 0 & 0 & 0 & 0 & 0\\
0 &   -0.6 - 3527.3i & 0 & 0 & 0 & 0 \\
0 & 0 & -1.2 + 658.4i & 0 & 0 & 0 \\
0 & 0 & 0 & -1.2 - 658.4i & 0 & 0 \\
0 & 0 & 0 & 0 & -26.5 + 8778i & 0 \\
0 & 0 & 0 & 0 & 0 & -26.5 - 8778i 
\end{pmatrix}  
\begin{pmatrix}
        p_{1} \\ p_{2} \\ p_{3} \\ p_{4} \\ p_{5} \\ p_{6}
    \end{pmatrix}  \\ 
    & + \sum_{2\leq |\vec{\alpha}| \leq 3} \vec{c}_{\vec{\alpha}}\    p_{1}^{\alpha_{1}}\ p_{2}^{\alpha_{2}}\  p_{3}^{\alpha_{3}}\ p_{4}^{\alpha_{4}}\  p_{5}^{\alpha_{5}}\ p_{6}^{\alpha_{6}}. \nonumber   
    \label{eq:Appnedix_Ex2.1.1.RegularRegression}
\end{align}
Already at the linear level, the eigenvalues corresponding to the two slower modes are clearly inaccurate. This is due to overfitting, where the polynomial model used here features 83 monomials, in contrast to 33 monomials used to learn \eqref{eq:Ex2.1.1.ConstrainedRegression}. Constrained regression therefore avoids overfitting by adjusting the choice of monomials based on the domain of training data, which we infer via the PSDs (see Section \ref{subsection:trainingdata}).
\subsection{Example 5.1.2: Regression of Reduced Dynamics}
\label{subsection:Appendix_ex5.2.2}
To illustrate the benefit of constrained regression, we compare the reduced dynamics model \eqref{eq:Ex2.1.1.ConstrainedRegression} with the one obtained by directly fitting a cubic polynomial, which yields

\begin{align}
\dot{\vec{p}} 
    =&
     \begin{pmatrix}    
 -1.5 + 3556i & 0 & 0 & 0 & 0 & 0\\
0 &   -1.5 - 3556i & 0 & 0 & 0 & 0 \\
0 & 0 & -2 + 657.7i & 0 & 0 & 0 \\
0 & 0 & 0 & -2 - 657.7i & 0 & 0 \\
0 & 0 & 0 & 0 & -26.4 + 8778i & 0 \\
0 & 0 & 0 & 0 & 0 & -26.4 - 8778i 
\end{pmatrix}  
\begin{pmatrix}
        p_{1} \\ p_{2} \\ p_{3} \\ p_{4} \\ p_{5} \\ p_{6}
    \end{pmatrix}  \\ 
    & + \sum_{2\leq |\vec{\alpha}| \leq 3} \vec{c}_{\vec{\alpha}}\    p_{1}^{\alpha_{1}}\ p_{2}^{\alpha_{2}}\  p_{3}^{\alpha_{3}}\ p_{4}^{\alpha_{4}}\  p_{5}^{\alpha_{5}}\ p_{6}^{\alpha_{6}}. \nonumber   
    \label{eq:Appnedix_Ex2.1.1.RegularRegression}
\end{align}
Even at the linear level, the eigenvalues associated with the two slower modes are noticeably inaccurate. The cause is overfitting, as the polynomial model here contains 83 monomials, whereas only 33 were used to learn \eqref{eq:Ex2.1.1.ConstrainedRegression}. Constrained regression prevents overfitting by tailoring the set of monomials to the domain of the training data, which we identify through the PSDs (see Section \ref{subsection:trainingdata}).

\end{appendices}

    \vspace{-1.5ex}
    \bibliographystyle{elsarticle-num}     
    %\renewcommand{\refname}{}
%Where the bibliography will be printed
    \bibliography{references}
  % \printbibliography
\end{document}